\documentclass[11pt]{article}
\usepackage[T1]{fontenc}
\usepackage{lmodern}
\usepackage[margin=1in]{geometry}
\usepackage{amsmath,amssymb,amsthm}
\usepackage{booktabs}
\usepackage{enumitem}
\usepackage[hidelinks]{hyperref}

\newtheorem{theorem}{Theorem}[section]
\newtheorem{lemma}[theorem]{Lemma}
\newtheorem{corollary}[theorem]{Corollary}
\theoremstyle{definition}
\newtheorem{definition}[theorem]{Definition}

\setlist[enumerate]{label=(\roman*)}

\newcommand{\Aut}{\operatorname{Aut}}
\newcommand{\Sym}{\operatorname{Sym}}
\newcommand{\AGL}{\operatorname{AGL}}
\newcommand{\Fix}{\operatorname{Fix}}
\newcommand{\D}{\mathcal{D}}
\newcommand{\Z}{\mathbb{Z}}

\title{Enumeration and Automorphisms of Hamiltonian Decompositions\\ of Complete Graphs and Cocktail Party Graphs}
\author{Yeow Meng Chee\thanks{Singapore University of Technology and Design. Corresponding author. Email: \texttt{ymchee@sutd.edu.sg}.}
\and Fei Gao\thanks{Institute of Advanced Intelligence and Computing (IAIC), Agency for Science, Technology and Research (A*STAR). Email: \texttt{gaofei@a-star.edu.sg}.}
\and Tuan Thanh Nguyen\thanks{Singapore University of Technology and Design. Email: \texttt{tuanthanh\_nguyen@sutd.edu.sg}.}}
\date{}

\begin{document}
\maketitle

\begin{abstract}
A Hamiltonian decomposition of a graph is a partition of its edge set into Hamilton cycles. Let $G_n$ be the complete graph $K_n$ for odd $n$, and the cocktail party graph $K_n - I$ for even $n$, where $I$ is a perfect matching. Let $N(G_n)$ be the number of nonisomorphic Hamiltonian decompositions of $G_n$, and let $Z_q(G_n)$ be the number of those with automorphism group $\Z_q$. We prove that, for $q$ a prime or $q = 4$,
\[
\frac{\log Z_q(G_n)}{\log N(G_n)} = \frac{1}{q} + o(1)
\]
as $n \to \infty$ through the orders at which an automorphism of order $q$ can exist. Hence, almost all decompositions with a nontrivial automorphism group have automorphism group $\Z_2$. For the decompositions with an automorphism group of order greater than $2$, the corresponding ratio is $1/b(n) + o(1)$. Here, $b(n)$ is the least order, among the odd primes and $4$, of an automorphism that can exist at the order $n$. We also show that $K_{13}$ has $4{,}914{,}933{,}815{,}959{,}953$ nonisomorphic Hamiltonian decompositions, and that $K_{12} - I$ has $566{,}405{,}345{,}587$. Finally, we classify the Hamiltonian decompositions of $K_{13}$ and $K_{15}$ with a nontrivial automorphism group.
\end{abstract}

\section{Introduction}

A Hamiltonian decomposition of a graph is a partition of its edge set into Hamilton cycles. Walecki's construction, published by Lucas~\cite{Lucas}, gives a Hamiltonian decomposition of the complete graph $K_n$ for every odd $n \geq 3$. Counting these decompositions is much harder than constructing one. Glebov et al.~\cite{GLS} proved that $K_n$ has $n^{(1+o(1))n^2/2}$ Hamiltonian decompositions on a given vertex set. Up to isomorphism, the exact number is known only for small $n$. Colbourn~\cite{Colbourn} found $1$, $2$, and $122$ isomorphism classes for $n = 5$, $7$, and $9$, and Mutoh~\cite{Mutoh} determined that $K_{11}$ has $22{,}691{,}203$ isomorphism classes. This paper studies how the number of isomorphism classes depends on the automorphism group. We prove an asymptotic law that relates the two, and we use the automorphism groups to extend the exact enumeration.

For even $n$, the complete graph $K_n$ does not have a Hamiltonian decomposition. The standard object is a Hamiltonian decomposition of the cocktail party graph $K_n - I$, where $I$ is a perfect matching. Let $G_n$ denote $K_n$ for odd $n$, and $K_n - I$ for even $n$. Let $N(G_n)$ be the number of isomorphism classes of Hamiltonian decompositions of $G_n$. For $q \geq 2$, let $Z_q(G_n)$ be the number of these classes with automorphism group $\Z_q$. The theorem of Glebov et al.\ gives $N(G_n) = n^{(1/2+o(1))n^2}$.

Our main result is the following law for the distribution of automorphism groups. Let $q$ be a prime or $q = 4$. Then
\begin{equation}\label{eq:law}
\frac{\log Z_q(G_n)}{\log N(G_n)} = \frac{1}{q} + o(1)
\end{equation}
as $n \to \infty$ through the orders described next. For odd $n$, these are all orders if $q = 2$, the orders $n \equiv 0$ or $1 \pmod q$ if $q$ is an odd prime, and the orders $n \equiv 1 \pmod 4$ if $q = 4$. For even $n$, they are all orders if $q$ is $2$ or $4$, and the orders $n \equiv 0$ or $2 \pmod q$ if $q$ is an odd prime. At every other order, a Hamiltonian decomposition of $G_n$ does not have an automorphism of order $q$. Thus, the automorphism group $\Z_q$ asymptotically divides the logarithm of the number of isomorphism classes by $q$. Equivalently, $Z_q(G_n) = n^{(1/(2q)+o(1))n^2}$. We also prove that, for every prime $p$, almost all isomorphism classes with an automorphism of order $p$ have automorphism group $\Z_p$. Hence, almost every decomposition with a nontrivial automorphism group has automorphism group $\Z_2$.

Let $T(G_n)$ be the number of isomorphism classes with an automorphism group of order greater than $2$. The law~\eqref{eq:law} extends to these classes in the form
\begin{equation}\label{eq:lawT}
\frac{\log T(G_n)}{\log N(G_n)} = \frac{1}{b(n)} + o(1)
\end{equation}
as $n \to \infty$. For odd $n$, the integer $b(n)$ is the least odd prime dividing $n(n-1)$, or $4$ if $n \equiv 1 \pmod 4$ and this prime exceeds $4$. For even $n$, it is $3$ if $3$ divides $n(n-2)$, and $4$ otherwise. In both cases, $b(n)$ is the least $q \geq 3$ for which~\eqref{eq:law} applies at the order $n$.

For $q = 2$, the lower bound for $Z_q(G_n)$ comes from a bijection. It maps the decompositions of $K_n$ invariant under an involution to the families of Hamilton paths on $(n-1)/2$ vertices that cover every pair of vertices twice. For odd $q$ and for $q = 4$, it comes from a random graph $J$ and an automorphism $g$ of order $q$. The translates of $J$ under the powers of $g$, together with a few invariant Hamilton cycles, partition the edges of $G_n$. Every Hamiltonian decomposition of $J$ then extends to a Hamiltonian decomposition of $G_n$ invariant under $g$. The theorem of Glebov et al.~\cite{GLS} on pseudorandom regular graphs gives the number of Hamiltonian decompositions of $J$. When $n \equiv 0 \pmod 8$, the construction for $q = 4$ needs a second random graph. Its Hamilton paths give $n/4$ Hamilton cycles that are reflected by $g^2$.

The automorphism groups of Hamiltonian decompositions, which are also called Hamiltonian cycle systems, have been studied for their own sake. Buratti et al.~\cite{BLT} studied the automorphism groups of even order of Hamiltonian decompositions of $K_n$. They proved that such a group has one involution, unless $n$ is a prime $p$ and the group is $\AGL(1,p)$. Bonisoli et al.~\cite{BBM} showed that $\AGL(1,p)$ is the full automorphism group of the unique doubly transitive Hamiltonian decomposition of $K_p$. Buratti and Del Fra~\cite{BDF} determined the odd $n$ for which $K_n$ has a Hamiltonian decomposition invariant under an $n$-cycle. These are the odd $n \neq 15$ that are not of the form $p^\alpha$ with $p$ prime and $\alpha \geq 2$. A Hamiltonian decomposition of $K_n$ is \emph{$1$-rotational} under a group $G$ if $G$ is an automorphism group that fixes one vertex and acts regularly on the others. Buratti, Rinaldi, and Traetta~\cite{BRT} proved that $G$ is then the full automorphism group, unless the decomposition is the doubly transitive one. They also gave a formula for the number of isomorphism classes of $1$-rotational decompositions. For $n = 11$, Colbourn~\cite{Colbourn} found the $3140$ isomorphism classes with a nontrivial automorphism group. For one-factorizations, enumerations analogous to ours were carried out by Dinitz et al.~\cite{DGM} for $K_{12}$, and by Kaski and \"Osterg\aa rd~\cite{KO} for $K_{14}$. In the latter work, the classes with a nontrivial automorphism group were classified separately. Hulpke, Kaski, and \"Osterg\aa rd~\cite{HKO} counted the main classes of Latin squares of order $11$ in the same way. They classified only the main classes with an autoparatopy group of order at least $3$.

By~\eqref{eq:law} with $q = 2$, the decompositions with a nontrivial automorphism group are rare. They form $n^{(1/4+o(1))n^2}$ of the $n^{(1/2+o(1))n^2}$ isomorphism classes, and for $K_{13}$, they form a fraction of about $5 \times 10^{-9}$. Their small number makes them accessible to exact computation. Our second result is a structure theorem for prime $n$. Every nontrivial automorphism group other than $\AGL(1,n)$ fixes one vertex, acts semiregularly on the other $n - 1$ vertices, and has at most one involution. Every element of a given order then has one cycle type. Counting pairs of a decomposition and an automorphism of each order gives the number of isomorphism classes with each automorphism group, without isomorphism testing. For $K_{13}$, we find $25{,}651{,}640$ isomorphism classes with a nontrivial automorphism group. With these, Burnside's lemma reduces the number $N(13)$ of isomorphism classes to the number $H(13)$ of labeled decompositions. We compute $H(13)$ by splitting each decomposition into two sets of three cycles. The union of three cycles is a $6$-regular graph on $13$ vertices whose complement is again $6$-regular, and there are only $367{,}860$ such graphs up to isomorphism. This gives $N(13) = 4{,}914{,}933{,}815{,}959{,}953$, which extends the enumeration of Colbourn and Mutoh by one order. For $K_{15}$, the structure theorem leaves the automorphism groups $\Z_2$, $\Z_3$, $\Z_5$, $\Z_7$, and $\Z_{14}$. We find $9{,}068{,}983{,}703{,}520$ isomorphism classes with a nontrivial automorphism group, and Burnside's lemma reduces $N(15)$ to $H(15)$.

Our third result concerns even orders. Jordon and Morris~\cite{JM} determined the even $n$ for which $K_n - I$ has a Hamiltonian decomposition invariant under an $n$-cycle. Bailey et al.~\cite{BBRT} determined the full automorphism groups of the decompositions that have an automorphism group of order $n - 2$ fixing two vertices. We determine the number of nonisomorphic Hamiltonian decompositions of $K_n - I$ for $n \leq 12$. For $K_{12} - I$, this number is $566{,}405{,}345{,}587$, and $3{,}014{,}347$ of these isomorphism classes have a nontrivial automorphism group. The method uses Burnside's lemma together with a count of the labeled decompositions that is memoized on isomorphism classes of graphs.

\section{Preliminaries}

Let $G$ be a graph with vertex set $V$ and edge set $E(G)$. We identify a subgraph of $G$ with its edge set. The graphs $G$ considered are $K_n$ for odd $n$ and $K_n - I$ for even $n$, where $I$ is a perfect matching of $K_n$. In both cases, $G$ is regular of degree $2k$, where $k = \lfloor (n-1)/2 \rfloor$.

\begin{definition}
A \emph{Hamiltonian decomposition} of $G$ is a set of $k$ Hamilton cycles of $G$ whose edge sets partition $E(G)$.
\end{definition}

A permutation $g \in \Sym(V)$ maps an edge $\{u, v\}$ to the edge $g\{u, v\} = \{g(u), g(v)\}$, a Hamilton cycle $C$ to the Hamilton cycle $gC = \{ge : e \in C\}$, and a set $\D$ of Hamilton cycles to $g\D = \{gC : C \in \D\}$.

\begin{definition}
Two Hamiltonian decompositions $\D$ and $\D'$ of $G$ are \emph{isomorphic} if there is a permutation $g \in \Sym(V)$ with $g\D = \D'$. Thus, $g$ maps each cycle of $\D$ onto a cycle of $\D'$. Such a permutation is an \emph{isomorphism} from $\D$ to $\D'$.
\end{definition}

\begin{definition}
An \emph{automorphism} of a Hamiltonian decomposition $\D$ is an isomorphism from $\D$ to itself. The automorphisms of $\D$ form the \emph{automorphism group} $\Aut(\D)$.
\end{definition}

An automorphism may permute the cycles of $\D$ and need not map any cycle to itself. For example, on $V = \Z_5$, the Hamilton cycles $C_1 = \{\{x, x+1\} : x \in \Z_5\}$ and $C_2 = \{\{x, x+2\} : x \in \Z_5\}$ form a Hamiltonian decomposition of $K_5$, and $x \mapsto 2x$ maps $C_1$ onto $C_2$ and $C_2$ onto $C_1$. We say that $\D$ is \emph{invariant} under $g$ if $g \in \Aut(\D)$, and that a cycle $C$ is invariant under $g$ if $gC = C$. An isomorphism between Hamiltonian decompositions of $K_n - I$ maps $I$, the set of edges of $K_n$ that they leave uncovered, onto $I$. Hence, it lies in the group $\Gamma = \{ g \in \Sym(V) : gE(G) = E(G) \}$, which is $\Sym(V)$ for $G = K_n$.

Let $H(G)$ be the number of Hamiltonian decompositions of $G$. Their isomorphism classes are the orbits of $\Gamma$, and $N(G)$ is the number of these orbits. For $X \subseteq \Gamma$, let $\Fix(X)$ be the set of Hamiltonian decompositions $\D$ of $G$ with $X \subseteq \Aut(\D)$, and write $\Fix(g)$ for $\Fix(\{g\})$. For $g \in \Gamma$, let $g^{\Gamma}$ be its conjugacy class and $C_\Gamma(g)$ its centralizer. Let $R$ be a set of representatives of the isomorphism classes. By Burnside's lemma, we have
\begin{equation}\label{eq:burnside}
N(G) = \frac{1}{|\Gamma|} \sum_{g \in \Gamma} |\Fix(g)| = \sum_{g} \frac{|\Fix(g)|}{|C_\Gamma(g)|},
\end{equation}
where the second sum runs over representatives $g$ of the conjugacy classes of $\Gamma$. The following refinement counts the classes according to their automorphism groups.

\begin{lemma}\label{lem:incidence}
For every $g \in \Gamma$, we have
\[
\frac{|\Fix(g)|}{|C_\Gamma(g)|} = \sum_{\D \in R} \frac{|\Aut(\D) \cap g^{\Gamma}|}{|\Aut(\D)|}.
\]
\end{lemma}

\begin{proof}
Count the pairs $h, \D$ with $h \in g^{\Gamma}$ and $h \in \Aut(\D)$. Since $|\Fix(h)| = |\Fix(g)|$ for every $h \in g^{\Gamma}$, there are $|g^{\Gamma}| \, |\Fix(g)| = |\Gamma| \, |\Fix(g)| / |C_\Gamma(g)|$ such pairs. The isomorphism class of $\D \in R$ has $|\Gamma|/|\Aut(\D)|$ members, each contributing $|\Aut(\D) \cap g^{\Gamma}|$ pairs.
\end{proof}

Let $S(G)$ be the number of isomorphism classes of Hamiltonian decompositions of $G$ with a nontrivial automorphism group. For odd $n$, we write $H(n) = H(K_n)$, $N(n) = N(K_n)$, and $S(n) = S(K_n)$.

\section{Automorphisms of Hamiltonian Decompositions of $K_n$}

In this section, $n \geq 5$ is odd and $G = K_n$. The automorphism group of a Hamilton cycle of $K_n$ is the dihedral group of order $2n$.

\begin{lemma}[Buratti et al.~{\cite[proof of Theorem~3.2]{BLT}}]\label{lem:involution}
Let $\D$ be a Hamiltonian decomposition of $K_n$, and let $s \in \Aut(\D)$ be an involution. Then $sC = C$ for every $C \in \D$.
\end{lemma}

\begin{theorem}\label{thm:structure}
Let $\D$ be a Hamiltonian decomposition of $K_n$, let $A$ be a nontrivial subgroup of $\Aut(\D)$, and let $m = |A|$ and $d = \gcd(m, n)$. Then every nonidentity element of $A$ fixes at most one vertex, and $m$ divides $n(n-1)$. If $m$ divides $n$, then every orbit of $A$ on $V$ is regular. Otherwise, $A$ has one orbit of size $d$, and its other orbits are regular. If $m$ is even, then either $n$ is a prime $p$ and $\Aut(\D) = \AGL(1,p)$, or $A$ has one involution, fixes one vertex, and acts semiregularly on the other $n - 1$ vertices.
\end{theorem}

\begin{proof}
Let $g \in A$ fix two vertices $u$ and $v$. The member $C$ of $\D$ containing the edge $uv$ satisfies $gC = C$. Thus, $g$ acts on the cycle $C$ as an automorphism fixing the adjacent vertices $u$ and $v$, and such an automorphism is trivial. Since $C$ spans $V$, we have $g = 1$. Hence, $A$ acts semiregularly on the $n(n-1)$ ordered pairs of distinct vertices, and $m$ divides $n(n-1)$. Counting the pairs $g, x$ with $g \in A \setminus \{1\}$ and $g(x) = x$, we have
\[
\sum_{O} \bigl( m - |O| \bigr) = \sum_{x \in V} \bigl( |A_x| - 1 \bigr) \leq m - 1,
\]
where $O$ runs over the orbits of $A$ on $V$. An orbit with $|O| < m$ has $|O| \leq m/2$ and contributes at least $m/2$, so there is at most one such orbit. If there is none, then $m$ divides $n$. Otherwise, its size $r$ divides $m$, and $n \equiv r \pmod{m}$, so $d = \gcd(m, r) = r$. If $m$ is even, Theorem~3.2 of Buratti et al.~\cite{BLT} shows that $\Aut(\D) = \AGL(1,p)$ with $n = p$, or $\Aut(\D)$ has one involution. In the second case, $A$ has one involution $s$, which is central in $A$. Since $n$ is odd, $s$ fixes a vertex $v$. Every element of $A$ commutes with $s$ and therefore fixes $v$, and, by the first statement, it does not fix another vertex.
\end{proof}

For prime $n$, let $V = \Z_n$, $\tau(x) = x+1$, and $\D_{\mathrm{cyc}} = \{C_1, \ldots, C_k\}$, where $C_d = \{\{x, x+d\} : x \in \Z_n\}$.

\begin{corollary}\label{cor:prime}
Let $n$ be prime, and let $\D$ be a Hamiltonian decomposition of $K_n$ with a nontrivial automorphism group. Then one of the following holds.
\begin{enumerate}
\item The decomposition $\D$ is isomorphic to $\D_{\mathrm{cyc}}$, and $\Aut(\D) \cong \AGL(1,n)$.
\item The group $\Aut(\D)$ fixes one vertex, acts semiregularly on the other vertices, has order dividing $n-1$, and has at most one involution. An element of $\Aut(\D)$ of order $e$ has cycle type $e^{(n-1)/e} 1^1$.
\end{enumerate}
\end{corollary}

\begin{proof}
Let $A = \Aut(\D)$. If $n$ divides $|A|$, then $A$ contains an element of order $n$, which is conjugate to $\tau$. Replacing $\D$ by an isomorphic decomposition, we may assume that $\tau \in A$. The orbits of $\langle \tau \rangle$ on $\D$ have length $1$ or $n$, and $|\D| = k < n$, so every member of $\D$ is invariant under $\tau$. The orbits of $\langle \tau \rangle$ on $E(K_n)$ are $C_1, \ldots, C_k$, so $\D = \D_{\mathrm{cyc}}$. Bonisoli et al.~\cite{BBM} proved that $\Aut(\D_{\mathrm{cyc}}) = \AGL(1,n)$, which gives (i). Otherwise, $\gcd(|A|, n) = 1$, and Theorem~\ref{thm:structure} gives (ii).
\end{proof}

For $n = 11$, Corollary~\ref{cor:prime} leaves the automorphism groups $\Z_2$, $\Z_5$, $\Z_{10}$, and $\AGL(1,11)$. For $n = 13$, it leaves $\Z_2$, $\Z_3$, $\Z_4$, $\Z_6$, $\Z_{12}$, $\Z_3 \rtimes \Z_4$, and $\AGL(1,13)$, where $\Z_4$ acts on $\Z_3$ by inversion. Apart from $\AGL(1,n)$, these are the groups of order dividing $n - 1$ with at most one involution.

\section{Asymptotic Enumeration by Automorphism Group}

This section proves the laws~\eqref{eq:law} and~\eqref{eq:lawT}. For a prime $p$, let $S_p(G_n)$ be the number of isomorphism classes of Hamiltonian decompositions of $G_n$ with an automorphism of order $p$. We call $n$ \emph{$p$-admissible} if $p = 2$, or $n$ is odd and $n \equiv 0$ or $1 \pmod p$, or $n$ is even and $n \equiv 0$ or $2 \pmod p$. Glebov et al.~\cite[Theorem~1.2]{GLS} proved that an $r$-regular graph on $n$ vertices with $r \geq (1/2 + \epsilon)n$ even has $r^{(1+o(1))nr/2}$ Hamiltonian decompositions. Since $H(G_n)/n! \leq N(G_n) \leq H(G_n)$, this gives
\begin{equation}\label{eq:Nasym}
N(G_n) = n^{(1/2+o(1))n^2}.
\end{equation}

\subsection{Upper Bounds}

The upper bounds rest on a bound for the number of Hamiltonian decompositions invariant under a subgroup of $\Gamma$.

\begin{lemma}\label{lem:count}
Let $G = G_n$, and let $A \leq \Gamma$. Then $|\Fix(A)| \leq n^{nk/|A| + O(n)}$, where the constant in $O(n)$ does not depend on $A$.
\end{lemma}

\begin{proof}
Let $\D \in \Fix(A)$. Let an element of $A$ fix both ends of an edge $e$, and let $C$ be the member of $\D$ containing $e$. This element maps $C$ to itself and fixes two adjacent vertices of $C$. An automorphism of a cycle that fixes two adjacent vertices is trivial, and $C$ spans $V$, so this element is the identity. Hence, $A$ acts semiregularly on the $2kn$ ordered pairs of adjacent vertices, and $|A| \leq 2kn \leq n^2$. Let $C_1, \ldots, C_t$ be representatives of the orbits of $A$ on $\D$, with stabilizers $B_1, \ldots, B_t$ in $A$. Then $\sum_i |A|/|B_i| = k$, and $\D$ is determined by $C_1, \ldots, C_t$. Let $B \leq A$, and let $C$ be a Hamilton cycle with $BC = C$. The group $B$ acts faithfully on $C$, as a subgroup of the dihedral group of order $2n$, so it is generated by at most two elements. Hence, there are at most $|A|^2 \leq n^4$ choices for each $B_i$, and at most $n^{4k+1}$ lists $B_1, \ldots, B_t$. Identify $C$ with the $n$-cycle on $\Z_n$. The action is given by an embedding of $B$ into the dihedral group, and there are at most $(2n)^2$ embeddings. A nonidentity element of the dihedral group fixes at most two vertices of $\Z_n$, so, by Burnside's lemma, the image of $B$ has at most $(n + 2|B|)/|B|$ orbits on $\Z_n$. An equivariant bijection from $\Z_n$ to $V$ is determined by its values on one vertex of each orbit. Hence, at most $(2n)^2 n^{n/|B| + 2}$ Hamilton cycles are invariant under $B$. Summing over the lists $B_1, \ldots, B_t$, we have
\[
|\Fix(A)| \leq \sum_{B_1, \ldots, B_t} \prod_{i=1}^{t} (2n)^2 n^{n/|B_i| + 2} \leq n^{4k+1} \max_{B_1, \ldots, B_t} n^{\sum_i n/|B_i| + O(k)} = n^{nk/|A| + O(n)},
\]
since $\sum_i n/|B_i| = (n/|A|) \sum_i |A|/|B_i| = nk/|A|$ for every list.
\end{proof}

\begin{theorem}\label{thm:upper}
Let $p$ be a prime. Then
\[
S_p(G_n) \leq n^{n^2/(2p) + O(n)}, \qquad S_p(G_n) - Z_p(G_n) \leq n^{n^2/(4p) + O(n)}, \qquad T(G_n) \leq n^{n^2/6 + O(n)}.
\]
If $p$ is odd and $n$ is not $p$-admissible, then $S_p(G_n) = 0$.
\end{theorem}

\begin{proof}
There are at most $n!$ elements $g$ of order $p$, and at most $(n!)^2$ subgroups generated by two elements. A class counted by $S_p(G_n)$ meets $\Fix(g)$ for some $g$ of order $p$. A class counted by $S_p(G_n) - Z_p(G_n)$ has automorphisms $g$ of order $p$ and $h \notin \langle g \rangle$, and $|\langle g, h \rangle| \geq 2p$. A group of order greater than $2$ contains an element of order at least $3$ or a subgroup $\Z_2^2$. Hence, a class counted by $T(G_n)$ meets $\Fix(A)$ for some subgroup $A$ of order at least $3$ generated by two elements. Lemma~\ref{lem:count} with $k \leq n/2$ gives the three bounds. Let $p$ be odd, and let $g \in \Aut(\D)$ have order $p$. If $g$ maps some $C \in \D$ to itself, then it acts on $C$ as a rotation of order $p$, so $p$ divides $n$. Otherwise, $p$ divides $|\D| = k$, so $n \equiv 1 \pmod p$ for odd $n$ and $n \equiv 2 \pmod p$ for even $n$.
\end{proof}

\subsection{Automorphisms of Prime Order}

The lower bounds for $p = 2$ come from a description of the decompositions invariant under an involution. Akiyama et al.~\cite{AKN} and Brualdi and Schroeder~\cite{BS} studied the existence of Hamiltonian decompositions of $K_n$ and $K_n - I$ in which an involution fixes every cycle. Let $X$ be a set of size $k \geq 2$, and let $s$ be the involution of $\{\infty\} \cup (X \times \{0, 1\})$ that fixes $\infty$ and maps $(x, c)$ to $(x, 1-c)$. Consider a family of $k$ directed Hamilton paths of $K_X$ in which each edge of each path is coloured red or blue. The family is \emph{admissible} if it satisfies the following conditions. Every vertex of $X$ is the initial vertex of one path and the terminal vertex of one path. Every pair of vertices of $X$ is a red edge of one path and a blue edge of one path.

\begin{lemma}\label{lem:lift}
The Hamiltonian decompositions of $K_{2k+1}$ on $\{\infty\} \cup (X \times \{0, 1\})$ invariant under $s$ correspond bijectively to the admissible families.
\end{lemma}

\begin{proof}
Let $\D$ be invariant under $s$. By Lemma~\ref{lem:involution}, $sC = C$ for every $C \in \D$, so $s$ acts on $C$ as the reflection through $\infty$, and $C = \infty, a_1, \ldots, a_k, s(a_k), \ldots, s(a_1), \infty$. Let $a_i = (x_i, c_i)$. Then $x_1, \ldots, x_k$ is a directed Hamilton path $P$ of $K_X$. Colour its edge $x_i x_{i+1}$ red if $c_{i+1} = c_i$ and blue otherwise. Replacing each $a_i$ by $s(a_i)$ gives the same coloured path, and $C$ is recovered from it. The cycle $C$ contains the two edges from $\infty$ to $(x_1, 0)$ and $(x_1, 1)$, and the edge $\{(x_k, 0), (x_k, 1)\}$. For each edge $x_i x_{i+1}$ of $P$, it contains the two edges $\{(x_i, c), (x_{i+1}, c)\}$ if the edge is red, and the two edges $\{(x_i, c), (x_{i+1}, 1-c)\}$ if it is blue. Hence, $k$ such cycles partition the edges of $K_{2k+1}$ if and only if their coloured paths form an admissible family.
\end{proof}

In an admissible family, every pair of vertices of $X$ is an edge of exactly two of the paths, with different colours. Either assignment of these two colours gives an admissible family. Hence, the number of decompositions invariant under $s$ is
\begin{equation}\label{eq:U}
|\Fix(s)| = 2^{\binom{k}{2}} \, U(k),
\end{equation}
where $U(k)$ is the number of families $(P_x)_{x \in X}$ of directed Hamilton paths of $K_X$ with the following properties. The path $P_x$ starts at $x$, the terminal vertices are distinct, and every pair of vertices is an edge of exactly two of the paths.

\begin{lemma}\label{lem:subdivide}
Let $\D$ be a Hamiltonian decomposition of $K_{2k+1}$ invariant under an involution $s$ with fixed vertex $\infty$. Then there is a Hamiltonian decomposition of $K_{2k+2} - I$ invariant under an involution, from which $\D$ is determined.
\end{lemma}

\begin{proof}
By Lemma~\ref{lem:involution}, every cycle of $\D$ is invariant under $s$, so it contains one of the $k$ edges $\{x, s(x)\}$ with $x \neq \infty$. Add a vertex $w$, and in each cycle replace the edge $\{x, s(x)\}$ by the edges $\{x, w\}$ and $\{w, s(x)\}$. The resulting $k$ Hamilton cycles partition the edges of $K_{2k+2} - I$, where $I = \{\{\infty, w\}\} \cup \{\{x, s(x)\} : x \neq \infty\}$. Extending $s$ by $s(w) = w$, every new cycle is invariant under $s$. Deleting $w$ and restoring the edges $\{x, s(x)\}$ recovers $\D$.
\end{proof}

For odd $p$, we construct a graph $J$ whose translates under an automorphism of order $p$, together with a few invariant Hamilton cycles, partition $E(G_n)$. Let $p$ be an odd prime, let $X$ be a set of size $m$, let $V = (X \times \Z_p) \cup F$ with $|F| \leq 2$, and let $g$ map $(x, i)$ to $(x, i+1)$ and fix $F$ pointwise. The \emph{fibre} of $x \in X$ is $\{x\} \times \Z_p$. For distinct $x, y \in X$ and $a \in \Z_p$, let
\[
M_{xy}(a) = \{\{(x, i), (y, a - i)\} : i \in \Z_p\}, \qquad L_x = \{\{(x, i), (x, -i)\} : 1 \leq i \leq (p-1)/2\}.
\]
The orbits of $\langle g \rangle$ on the edges between the fibres of $x$ and $y$ are the perfect matchings $\{\{(x, t), (y, t + \delta)\} : t \in \Z_p\}$, $\delta \in \Z_p$. Since $p$ is odd, $a - 2i$ runs over $\Z_p$ as $i$ does, so $M_{xy}(a)$ meets each of these orbits in one edge. Similarly, $L_x$ meets each orbit of $\langle g \rangle$ on the edges inside the fibre of $x$ in one edge.

\begin{lemma}\label{lem:reserve}
Let $Q = y_1, \ldots, y_m$ be a Hamilton cycle of $K_X$ with $m \geq 3$, and let $j \in \Z_p \setminus \{0\}$. Let $e_i = \{(y_i, j), (y_{i+1}, -j)\}$ for $1 \leq i \leq m$, where $y_{m+1} = y_1$, except that $e_1 = \{(y_1, -j), (y_2, -j)\}$ and $e_m = \{(y_m, j), (y_1, j)\}$ if $p$ divides $m$. Then the union $C(Q, j)$ of the orbits of $\langle g \rangle$ on $e_1, \ldots, e_m$ is a Hamilton cycle on $X \times \Z_p$ invariant under $g$. For every $x \in X$, the edges $e_i$ meet the fibre of $x$ in $(x, j)$ and $(x, -j)$.
\end{lemma}

\begin{proof}
The orbit of an edge $\{(y_i, c), (y_{i+1}, c + \delta_i)\}$ is a perfect matching between the two fibres, so $C(Q, j)$ is $2$-regular. Following it once around $Q$ from $(y_1, t)$ leads to $(y_1, t + \sigma)$, where $\sigma = \sum_i \delta_i$ is $-2jm$ if $p \nmid m$ and $-2j(m-2) = 4j$ if $p \mid m$. Since $\sigma \neq 0$, the cycle through $(y_1, 0)$ visits all of $X \times \Z_p$. The last statement is read off from the definition.
\end{proof}

\begin{lemma}\label{lem:construct}
Let $p$ be an odd prime. For every $\delta \in (0, 1/2)$, there is $\gamma > 0$ such that the following holds for every sufficiently large $p$-admissible $n$. There are an element $g \in \Gamma$ of order $p$ and an $r$-regular spanning subgraph $J$ of $G_n$ with the following properties. The degree $r \geq n/p - 2$ is even, $J$ has at least $\gamma n^2$ edges between any sets $A, B \subseteq V$ with $|A| \geq \delta^2 n$ and $|B| \geq (1/2 - \delta)n$, and $|\Fix(g)| \geq H(J)$.
\end{lemma}

\begin{proof}
Let $m = \lfloor n/p \rfloor$, and let $F$ be empty if $p \mid n$, $F = \{\infty\}$ if $n \equiv 1$, and $F = \{u, w\}$ if $n \equiv 2 \pmod p$. For even $n$, let $\pi$ be a perfect matching of $K_X$, and let $I = \{\{(x, i), (y, i)\} : xy \in \pi, \, i \in \Z_p\}$, together with $\{u, w\}$ if $F = \{u, w\}$. We choose a set $R$ of invariant Hamilton cycles and a graph $J$ meeting every orbit of $\langle g \rangle$ on $E(G_n) \setminus \bigcup R$ in one edge. Then the translates $g^t J$, $t \in \Z_p$, and the cycles of $R$ partition $E(G_n)$. For every Hamiltonian decomposition $\mathcal{H}$ of $J$, the set $\mathcal{H} \cup g\mathcal{H} \cup \cdots \cup g^{p-1}\mathcal{H} \cup R$ is a Hamiltonian decomposition in $\Fix(g)$. Its members contained in $J$ form $\mathcal{H}$, so $|\Fix(g)| \geq H(J)$.

\emph{Odd $n \equiv 1 \pmod p$.} Here $m$ is even. Let $R = \emptyset$ and let $J$ consist of the edges $\{\infty, (x, 0)\}$, the sets $L_x$, and the matchings $M_{xy}(a_{xy})$ for all pairs $x, y$. Then $J$ is $m$-regular.

\emph{Even $n \equiv 2 \pmod p$.} Here $m$ is even. Let $R = \emptyset$ and let $J$ consist of the edges $\{u, (x, 0)\}$ and $\{w, (x, 0)\}$, the sets $L_x$, the matchings $M_{xy}(a_{xy})$ for $xy \notin \pi$, and the sets $M_{xy}(0) \setminus \{\{(x, 0), (y, 0)\}\}$ for $xy \in \pi$. Then $J$ is $m$-regular.

\emph{Odd $n \equiv 0 \pmod p$.} Here $m$ is odd. Let $Q_1, \ldots, Q_{(p-1)/2}$ be edge-disjoint Hamilton cycles of $K_X$, which exist for $m \geq p$, and let $R = \{C(Q_j, j)\}$. Let $J$ consist of the following sets. The first are the sets $L_x$, and the matchings $M_{xy}(a_{xy})$ for the pairs $xy$ that do not lie on a cycle $Q_j$. The others are the sets $M_{xy}(a) \setminus \{e_i\}$, one for each edge $e_i$ of Lemma~\ref{lem:reserve}. Here, $e_i$ joins the fibres of $x$ and $y$, and $a$ is the unique parameter with $e_i \in M_{xy}(a)$. By Lemma~\ref{lem:reserve}, the deleted edges meet each fibre in its $p - 1$ vertices $(x, i)$ with $i \neq 0$, so $J$ is $(m-1)$-regular.

\emph{Even $n \equiv 0 \pmod p$.} Here $m$ is even. Let $Q_1, \ldots, Q_{p-1}$ be edge-disjoint Hamilton cycles of $K_X - \pi$, which exist for $m \geq 2p$, and let $R = \{C(Q_j, \lceil j/2 \rceil)\}$. As in the previous case, $J$ contains the sets $L_x$, the matchings $M_{xy}(a_{xy})$ for the pairs $xy \notin \pi$ that do not lie on a cycle $Q_j$, and the sets $M_{xy}(a) \setminus \{e_i\}$. It also contains the sets $M_{xy}(0) \setminus \{\{(x, 0), (y, 0)\}\}$ for $xy \in \pi$. The deleted edges meet each fibre twice in each vertex $(x, i)$ with $i \neq 0$ and once in $(x, 0)$, so $J$ is $(m-2)$-regular.

In each case, the parameters $a_{xy}$ that were not fixed above belong to all but at most $pm$ of the pairs $x, y$. Choose them independently and uniformly at random. Let $A$ and $B$ be as in the statement. A pair $(v, v') \in A \times B$ with $v = (x, i)$ and $v' = (y, i')$ in such a pair of fibres is an edge of $J$ with probability $1/p$. Since every fibre lies in at most $p$ pairs of fibres with fixed parameters, at most $O(n)$ pairs of $A \times B$ are not of this kind. Let $\gamma = \delta^2(1/2 - \delta)/(8p)$. The expected number $\mu$ of pairs in $A \times B$ that are edges of $J$ satisfies $\mu \geq (|A||B| - O(n))/p \geq 4\gamma n^2$ for large $n$. Changing one parameter $a_{xy}$ changes this number by at most $4p$, and there are fewer than $n^2$ parameters. By the bounded differences inequality, the number is less than $\mu/2$ with probability at most $\exp(-\mu^2/(32 p^2 n^2)) = \exp(-\Omega(n^2))$. There are at most $4^n$ pairs $A, B$. Hence, for large $n$, some choice of the parameters gives at least $2\gamma n^2$ pairs in $A \times B$ that are edges of $J$, for all such $A$ and $B$ simultaneously. Then $J$ has at least $\gamma n^2$ edges between $A$ and $B$.
\end{proof}

\begin{theorem}\label{thm:asym}
Let $p$ be a prime. As $n \to \infty$ through $p$-admissible values,
\[
S_p(G_n) = n^{(1/(2p)+o(1))n^2}, \qquad 1 - \frac{Z_p(G_n)}{S_p(G_n)} \leq n^{-(1/(4p)+o(1))n^2}.
\]
Consequently, as $n \to \infty$,
\[
S(G_n) = n^{(1/4+o(1))n^2}, \qquad \frac{S(G_n)}{N(G_n)} = n^{-(1/4+o(1))n^2}, \qquad \frac{T(G_n)}{S(G_n)} \leq n^{-(1/12+o(1))n^2},
\]
so almost every isomorphism class with a nontrivial automorphism group has automorphism group $\Z_2$.
\end{theorem}

\begin{proof}
By Theorem~\ref{thm:upper}, it suffices to prove that $|\Fix(g)| \geq n^{(1/(2p)+o(1))n^2}$ for some $g$ of order $p$, since each isomorphism class contains at most $n!$ decompositions. The statements about $S(G_n)$ and $T(G_n)$ then follow from Theorem~\ref{thm:upper}, \eqref{eq:Nasym} and $Z_2(G_n) \leq S(G_n) \leq \sum_{q \leq n} S_q(G_n)$.

Let $p$ be odd, and let $\epsilon \in (0, 1/10)$. Glebov et al.~\cite[Theorem~1.3]{GLS} give $\delta > 0$ with the following property, for every $\gamma > 0$ and every sufficiently large $n$. Suppose that an $r$-regular graph on $n$ vertices, with $r \geq n/(2p)$ even, has at least $\gamma n^2$ edges between any two sets of vertices of sizes at least $\delta^2 n$ and $(1/2 - \delta)n$. Then this graph has at least $r^{(1-5\epsilon)rn/2}$ Hamiltonian decompositions. Lemma~\ref{lem:construct} gives $|\Fix(g)| \geq H(J) \geq r^{(1-5\epsilon)rn/2}$ with $r \geq n/p - 2$, which is at least $n^{(1-6\epsilon)n^2/(2p)}$ for large $n$.

Let $p = 2$. Let $n = 2k+1$ be odd, and let $K_{k+1}$ have vertex set $\{\infty'\} \cup X$ with $|X| = k$. Deleting $\infty'$ from a Hamilton cycle of $K_{k+1}$ leaves a Hamilton path on $X$.

Suppose that $k$ is even. Let $\D_1$ and $\D_2$ be Hamiltonian decompositions of $K_{k+1}$. Colour the edges of the $k/2$ paths obtained from $\D_1$ red, and colour the edges of the $k/2$ paths obtained from $\D_2$ blue.

Suppose that $k$ is odd, and let $X = \{1, \ldots, k\}$. Let $I_1 = \{\{1,2\}, \{3,4\}, \ldots, \{k-2,k-1\}, \{k, \infty'\}\}$ and $I_2 = \{\{1, \infty'\}, \{2,3\}, \{4,5\}, \ldots, \{k-1,k\}\}$. Let $\D_1$ be a Hamiltonian decomposition of $K_{k+1} - I_1$, and let $\D_2$ be a Hamiltonian decomposition of $K_{k+1} - I_2$. Colour the edges of the $(k-1)/2$ paths obtained from $\D_1$ red, and colour the edges of the $(k-1)/2$ paths obtained from $\D_2$ blue. The edges of $I_1$ within $X$, coloured red, and the edges of $I_2$ within $X$, coloured blue, form the remaining Hamilton path $1, 2, \ldots, k$.

In both cases, every pair of vertices of $X$ is a red edge of one path and a blue edge of one path. The coloured paths determine the pair $\D_1, \D_2$. A vertex $x$ that is an endpoint of $a_x$ of the paths lies on $2k - a_x$ of their edges. Every pair containing $x$ is covered twice, so $x$ lies on $2(k-1)$ edges, and hence $a_x = 2$. Joining the endpoints of each path gives a $2$-regular multigraph on $X$, and orienting each of its components cyclically gives an admissible family. By Lemma~\ref{lem:lift}, $|\Fix(s)| \geq H(G_{k+1})^2 = k^{(1+o(1))k^2}$. For even $n = 2k+2$, Lemma~\ref{lem:subdivide} gives an involution of $K_n - I$ invariant under at least as many decompositions.

\end{proof}

\subsection{Automorphisms of Order Four}

Let $n$ be odd. By Theorem~\ref{thm:structure}, an element of order $4$ of $\Aut(\D)$ fixes one vertex and acts semiregularly on the others, unless $\Aut(\D) = \AGL(1,p)$ with $n = p$. The group $\AGL(1,p)$ has an element of order $4$ only if $4$ divides $p - 1$. Hence, automorphisms of order $4$ occur only for $n \equiv 1 \pmod 4$. We identify $X \times \{0, 1\}$ with $X \times \Z_2$.

\begin{lemma}\label{lem:liftz4}
Let $k = 2m$, let $\tau$ be a fixed-point-free involution of $X$, and let $f \colon X \to \Z_2$ satisfy $f(x) + f(\tau x) = 1$. Let $g$ fix $\infty$ and map $(x, c)$ to $(\tau x, c + f(x))$. Then $g^2 = s$, and at least $H(2m+1)/2^m$ Hamiltonian decompositions of $K_{4m+1}$ on $\{\infty\} \cup (X \times \Z_2)$ are invariant under $g$.
\end{lemma}

\begin{proof}
We have $g^2(x, c) = (x, c + f(x) + f(\tau x)) = s(x, c)$. The element $g$ commutes with $s$ and maps $(x_i, c_i)$ to $(\tau x_i, c_i + f(x_i))$. We identify red and blue with $0$ and $1$. For a coloured path $P = x_1, \ldots, x_k$, let $P'$ be the coloured path $\tau x_1, \ldots, \tau x_k$ in which the colour of the edge $\tau x_i \, \tau x_{i+1}$ is the colour of $x_i x_{i+1}$ in $P$ plus $f(x_i) + f(x_{i+1})$. Then, in the notation of the proof of Lemma~\ref{lem:lift}, $g$ maps the cycle of $P$ to the cycle of $P'$. A decomposition invariant under $s$ is therefore invariant under $g$ if and only if its admissible family is closed under $P \mapsto P'$. Note that $P'' = P$.

Let $\D'$ be a Hamiltonian decomposition of $K_{2m+1}$ on $\{\infty'\} \cup X$. Deleting $\infty'$ gives $m$ Hamilton paths of $K_X$ that cover every pair of vertices once, and their endpoints form a perfect matching $M$ of $X$. The edges of $M$ and the pairs $\{x, \tau x\}$ form cycles alternating between the two kinds of edges. Choosing alternate vertices around each such cycle selects one endpoint of each edge of $M$ such that every pair $\{x, \tau x\}$ contains one selected vertex. Orient each path from its selected endpoint. Colour the edges of the $m$ paths so that $c_{\tau x \, \tau y} = c_{xy} + f(x) + f(y) + 1$ for every pair $\{x, y\} \neq \{\tau x, \tau y\}$, where $c_{xy}$ is the colour of the edge $xy$. The $m$ paths $P$ and the $m$ paths $P'$ are oriented so that every vertex is initial for one path and terminal for one path. A pair $\{x, y\} \neq \{\tau x, \tau y\}$ has colour $c_{xy}$ in its path $P$ and colour $c_{\tau x \, \tau y} + f(\tau x) + f(\tau y) = c_{xy} + 1$ in the path $P'$ obtained from the path containing $\{\tau x, \tau y\}$. A pair $\{x, \tau x\}$ has colours $c$ and $c + f(x) + f(\tau x) = c + 1$. Hence, the $2m$ paths form an admissible family closed under $P \mapsto P'$, and Lemma~\ref{lem:lift} gives a decomposition invariant under $g$. The decomposition determines the family, and $\D'$ is determined by the family and the choice of one path from each pair $P, P'$.
\end{proof}

For $n = 4m$, let $V = X \times \Z_4$ with $|X| = m$, and let $g$ map $(x, i)$ to $(x, i+1)$. For odd $m$, let $I = \{\{(x, i), (x, i+2)\} : x \in X, \, i \in \Z_4\}$. The orbits of $\langle g \rangle$ on $E(K_n - I)$ are the sets $\{\{(x, t), (y, t + \delta)\} : t \in \Z_4\}$ for distinct $x, y \in X$ and $\delta \in \Z_4$, and the sets $\{\{(x, t), (x, t+1)\} : t \in \Z_4\}$ for $x \in X$.

\begin{lemma}\label{lem:constructz4}
Let $m \geq 5$ be odd, and let $n = 4m$. For every $\delta \in (0, 1/2)$, there is $\gamma > 0$ such that, for sufficiently large $n$, there is an $(m-1)$-regular spanning subgraph $J$ of $K_n - I$ with the following properties. The graph $J$ has at least $\gamma n^2$ edges between any sets $A, B \subseteq V$ with $|A| \geq \delta^2 n$ and $|B| \geq (1/2 - \delta)n$, and $|\Fix(g)| \geq H(J)$.
\end{lemma}

\begin{proof}
Let $Q_0, \ldots, Q_{(m-3)/2}$ be a Hamiltonian decomposition of $K_X$, with each cycle oriented, and let $Q_0 = x_1, \ldots, x_m$. Let $R$ be the union of the orbits of the edges $\{(x_i, 0), (x_{i+1}, 1)\}$, $1 \leq i \leq m$, where $x_{m+1} = x_1$. Following $R$ once around $Q_0$ from $(x_1, t)$ leads to $(x_1, t + m)$, and $m$ is odd, so $R$ is a Hamilton cycle invariant under $g$. Let $J$ consist of the following edges. For each arc $x \to y$ of $Q_0$, take $\{(x, 0), (y, 0)\}$, $\{(x, 1), (y, 3)\}$, and $\{(x, 2), (y, 1)\}$, and for each $x \in X$, take $\{(x, 2), (x, 3)\}$. For each arc $x \to y$ of $Q_j$ with $j \geq 1$, take the edges $\{(x, c + s_{j,x}), (y, c' + s_{j,y})\}$ for $(c, c') \in \{(2, 2), (0, 1), (3, 1), (0, 3)\}$, where $s_{j,x} \in \Z_4$. The values $c' - c$ are $0$, $1$, $2$, and $3$, so $J$ meets every orbit of $\langle g \rangle$ on $E(K_n - I)$ not contained in $R$ in one edge. The edges taken for the arcs of $Q_0$ meet each fibre in $(x, 0)$, $(x, 1)$, and $(x, 2)$ as tails, and in $(x, 0)$, $(x, 3)$, and $(x, 1)$ as heads. Together with the edge $\{(x, 2), (x, 3)\}$, they contribute $2$ to every degree. The edges taken for an arc of $Q_j$ meet the fibre of its tail in the multiset $\{0, 0, 2, 3\} + s_{j,x}$, and the fibre of its head in $\{1, 1, 2, 3\} + s_{j,y}$. Hence, each $Q_j$ also contributes $2$ to every degree, and $J$ is $(m-1)$-regular. As in the proof of Lemma~\ref{lem:construct}, $|\Fix(g)| \geq H(J)$. Choose the shifts $s_{j,x}$ independently and uniformly at random. Let $xy$ be an edge of some $Q_j$ with $j \geq 1$. Two vertices in the fibres of $x$ and $y$ are adjacent in $J$ with probability $1/4$. Changing one shift changes the number of adjacent pairs in $A \times B$ by at most $16$. The argument of Lemma~\ref{lem:construct} with $p = 4$ gives $\gamma$.
\end{proof}

For even $m$, let $\pi$ be a perfect matching of $K_X$, and let $I = \{\{(x, i), (y, i)\} : xy \in \pi, \, i \in \Z_4\}$. The group $\langle g \rangle$ has $m$ orbits of size $2$ on $E(K_n - I)$, namely the sets $\{\{(x, t), (x, t+2)\} : t \in \Z_4\}$ for $x \in X$. Its other orbits have size $4$. They are the sets $\{\{(x, t), (x, t+1)\} : t \in \Z_4\}$ for $x \in X$, and the sets $O_{xy}(\delta) = \{\{(x, t), (y, t + \delta)\} : t \in \Z_4\}$ for distinct $x, y \in X$ and $\delta \in \Z_4$, where $\delta \neq 0$ if $xy \in \pi$. Let $\D$ be a decomposition invariant under $g$, and let $C \in \D$ contain an edge $\{v, g^2 v\}$. The element $g^2$ maps this edge to itself, and it maps every vertex to a different vertex. Hence, $g^2$ acts on $C$ as a reflection that maps two edges of $C$ to themselves. A reflection is not the square of an automorphism of a cycle, so $gC \neq C$. Hence, the $2m$ edges $\{v, g^2 v\}$ lie on $m$ cycles of $\D$, which $g$ permutes in pairs. These $m$ cycles are not translates of the cycles of a graph $J$ as in Lemma~\ref{lem:constructz4}, so the construction has two parts. A regular graph $J$ on $V$ supplies the Hamilton cycles that lie in orbits of size $4$ under $\langle g \rangle$, as before. A second graph $W$, invariant under $g^2$, supplies the $m$ cycles reflected by $g^2$, which lie in orbits of size $2$. To obtain these cycles, we pass to the quotient of $W$ by $g^2$, which has $2m$ vertices, and add one vertex to make it an $m$-regular graph $W^+$. Each Hamilton cycle of $W^+$ gives a Hamilton path of the quotient, and this path lifts to a Hamilton cycle reflected by $g^2$. A few Hamilton cycles invariant under $g$ cover the remaining edges. Every pair of Hamiltonian decompositions of $J$ and of $W^+$ then gives a decomposition invariant under $g$. The two graphs contribute equally to the exponent, since we show that
\begin{equation}\label{eq:twoparts}
|\Fix(g)| \geq H(J) \, H(W^+) \geq n^{(1/16+o(1))n^2} \cdot n^{(1/16+o(1))n^2} = n^{(1/8+o(1))n^2}.
\end{equation}

\begin{lemma}\label{lem:constructz4even}
Let $m \geq 6$ be even, and let $n = 4m$. For every $\delta \in (0, 1/2)$, there is $\gamma > 0$ such that the following holds for sufficiently large $n$. There are an $r$-regular graph $J$ on $V$, where $r \geq m/2 - 2$ is even, and an $m$-regular graph $W^+$ on $2m + 1$ vertices, with $|\Fix(g)| \geq H(J) \, H(W^+)$. Let $N$ be the number of vertices of either graph. Then this graph has at least $\gamma n^2$ edges between any sets $A$ and $B$ of its vertices with $|A| \geq \delta^2 N$ and $|B| \geq (1/2 - \delta) N$.
\end{lemma}

\begin{proof}
Let $Q_0, \ldots, Q_{m/2-2}$ be a Hamiltonian decomposition of $K_X - \pi$, with each cycle oriented, and let $Q_0 = x_1, \ldots, x_m$ and $x_{m+1} = x_1$. For an arc $x \to y$ and $c, c' \in \Z_4$, let $[c, c']$ denote the edge $\{(x, c), (y, c')\}$, which lies in $O_{xy}(c' - c)$. For $xy \in \pi$, we use the same notation with one of the two orders of $x$ and $y$. We call a vertex $(x, i)$ even or odd according to the parity of $i$.

Let $R_1$ be the union of the orbits of the following $m$ edges. They are the edge $[0, 0]$ of each arc $x_i \to x_{i+1}$ with $i < m$, and the edge $[0, 1]$ of the arc $x_m \to x_1$. Define $R_2$ in the same way with the edges $[0, 2]$ for $i < m$ and $[0, 3]$ for $i = m$. Define $R_3$ with the edges $[0, 3]$ for $i < m$ and $[0, 2]$ for $i = m$. Following $R_k$ once around $Q_0$ from $(x_1, t)$ leads to $(x_1, t + \sigma_k)$, where $\sigma_1 = 1$, $\sigma_2 = 2(m-1) + 3$, and $\sigma_3 = 3(m-1) + 2$ are odd. Hence, each $R_k$ is a Hamilton cycle invariant under $g$. Let $R = \{R_1, R_2, R_3\}$ if $m \equiv 0 \pmod 4$, and let $R = \{R_1\}$ if $m \equiv 2 \pmod 4$.

Let $W$ consist of the edges $e$ and $g^2 e$ for the following edges $e$.
\begin{enumerate}[label=(\alph*)]
\item The edge $\{(x, 0), (x, 1)\}$ for each $x \in X$.
\item The edges $[0, 1]$, $[1, 0]$, and $[1, 3]$ for each $xy \in \pi$.
\item The edge $[0, 1]$ of each arc $x_i \to x_{i+1}$ with $i < m$, and the edge $[0, 0]$ of the arc $x_m \to x_1$.
\item The edges $[s_{j,x}, s_{j,y}]$ and $[1 + s_{j,x}, 3 + s_{j,y}]$ of each arc $x \to y$ of $Q_j$ with $j \geq 1$, where $s_{j,x} \in \Z_4$.
\end{enumerate}
Let $J$ consist of the following edges.
\begin{enumerate}[label=(\alph*), start=5]
\item The edges $[s_{j,x}, 3 + s_{j,y}]$ and $[1 + s_{j,x}, 2 + s_{j,y}]$ of each arc $x \to y$ of $Q_j$ with $j \geq 1$.
\item If $m \equiv 2 \pmod 4$, the edges $[0, 2]$ and $[1, 0]$ of each arc $x_i \to x_{i+1}$ with $i$ odd, and the edges $[1, 3]$ and $[3, 2]$ of each such arc with $i$ even.
\end{enumerate}
On an arc $x \to y$ of $Q_j$ with $j \geq 1$, let $\sigma = s_{j,y} - s_{j,x}$. The edges in (d) lie in $O_{xy}(\sigma)$ and $O_{xy}(\sigma + 2)$, and those in (e) lie in $O_{xy}(\sigma + 3)$ and $O_{xy}(\sigma + 1)$. Consider the arc $x \to y$ of $Q_0$ with $x = x_i$. If $i < m$, then $O_{xy}(1)$ contains the edge in (c), and $O_{xy}(0)$ contains an edge of $R_1$. If $i = m$, then the roles of these two orbits are exchanged. The orbits $O_{xy}(2)$ and $O_{xy}(3)$ contain the two edges in (f) if $m \equiv 2 \pmod 4$, and they contain an edge of $R_2$ and an edge of $R_3$ if $m \equiv 0 \pmod 4$. For $xy \in \pi$, the edges in (b) lie in $O_{xy}(1)$, $O_{xy}(3)$, and $O_{xy}(2)$. Consequently, an orbit of size $4$ that is not contained in a member of $R$ is of one of the following kinds. Either it has one edge in $J$ and is disjoint from $W$, or it has one pair $e, g^2 e$ in $W$ and is disjoint from $J$. Therefore, the edges $\{v, g^2 v\}$, the graphs $W$ and $gW$, the graphs $g^t J$ for $t \in \Z_4$, and the members of $R$ partition $E(K_n - I)$.

The edges in (e) meet the fibre of the tail of an arc in $(x, s_{j,x})$ and $(x, 1 + s_{j,x})$, and the fibre of its head in $(y, 3 + s_{j,y})$ and $(y, 2 + s_{j,y})$. Hence, each $Q_j$ with $j \geq 1$ contributes $1$ to every degree of $J$. If $i$ is odd, the edges in (f) meet the fibre of the tail in $(x, 0)$ and $(x, 1)$, and the fibre of the head in $(y, 2)$ and $(y, 0)$. If $i$ is even, they meet the fibre of the tail in $(x, 1)$ and $(x, 3)$, and the fibre of the head in $(y, 3)$ and $(y, 2)$. Since $m$ is even, the two arcs of $Q_0$ at a fibre have indices of different parity, so (f) contributes $1$ to every degree. Hence, $J$ is $r$-regular, where $r = m/2 - 2$ if $m \equiv 0 \pmod 4$ and $r = m/2 - 1$ if $m \equiv 2 \pmod 4$, and $r$ is even.

In $W$, each arc in (d) contributes $1$ to the degree of every vertex of its two fibres, so (d) contributes $m - 4$ to every degree. Part (a) contributes $1$ to every degree, and (b) contributes $1$ to the even vertices and $2$ to the odd vertices. Part (c) contributes $1$ to every vertex outside the fibre of $x_1$. In the fibre of $x_1$, it contributes $2$ to the even vertices and $0$ to the odd vertices. Hence, a vertex $(x, i)$ with $x \neq x_1$ has degree $m - 1$ in $W$ if $i$ is even, and degree $m$ if $i$ is odd. For $x = x_1$, the two degrees are exchanged.

Let $Y$ be the set of the $2m$ pairs $\bar{v} = \{v, g^2 v\}$. Let $\overline{W}$ be the graph on $Y$ in which $\bar{v}$ and $\bar{w}$ are adjacent if $W$ has an edge between them. The pairs $e, g^2 e$ in (a) to (d) join distinct pairs of elements of $Y$, so $\bar{v}$ has the same degree in $\overline{W}$ as $v$ has in $W$. Let $S$ be the set of the elements of $Y$ of degree $m - 1$. It contains one of the two elements of $Y$ in each fibre, and $g$ maps $S$ onto $Y \setminus S$. Let $W^+$ be obtained from $\overline{W}$ by adding a vertex $\infty'$ adjacent to the $m$ elements of $S$. Then $W^+$ is $m$-regular.

Let $\mathcal{H}$ be a Hamiltonian decomposition of $J$, and let $\mathcal{K}$ be a Hamiltonian decomposition of $W^+$. Deleting $\infty'$ from a cycle $K \in \mathcal{K}$ leaves a Hamilton path $\bar{v}_1, \ldots, \bar{v}_{2m}$ of $\overline{W}$ with both ends in $S$. The representatives can be chosen such that $v_i v_{i+1} \in W$ for $1 \leq i < 2m$. Then $C_K = v_1, \ldots, v_{2m}, g^2 v_{2m}, \ldots, g^2 v_1$ is a Hamilton cycle with $g^2 C_K = C_K$. It consists of the edges of $W$ between consecutive pairs of the path and the edges $\{v_1, g^2 v_1\}$ and $\{v_{2m}, g^2 v_{2m}\}$. Every element of $S$ is an end of one of the $m/2$ paths. Hence, the cycles $C_K$ partition the union of $W$ and the set of edges $\{v, g^2 v\}$ with $\bar{v} \in S$. The cycles $gC_K$ partition the union of $gW$ and the set of the other edges $\{v, g^2 v\}$. Therefore, the cycles $C_K$ and $gC_K$ for $K \in \mathcal{K}$, the cycles $g^t C$ for $C \in \mathcal{H}$ and $t \in \Z_4$, and the members of $R$ form a Hamiltonian decomposition in $\Fix(g)$. Its members contained in $J$ form $\mathcal{H}$, and its members that contain an edge of $W$ determine $\mathcal{K}$. Hence, $|\Fix(g)| \geq H(J) \, H(W^+)$.

Choose the shifts $s_{j,x}$ independently and uniformly at random. Let $xy$ be an edge of some $Q_j$ with $j \geq 1$. Two vertices in the fibres of $x$ and $y$ are adjacent in $J$ with probability $1/8$. Two elements of $Y$ in these fibres are adjacent in $W^+$ with probability $1/2$. Changing one shift changes the number of adjacent pairs in $A \times B$ by at most $8$ in either graph. The argument of Lemma~\ref{lem:construct}, applied to both graphs, gives $\gamma$.
\end{proof}

\begin{theorem}\label{thm:z4}
As $n \to \infty$ through odd $n \equiv 1 \pmod 4$, and through even $n$, we have $Z_4(G_n) = n^{(1/8+o(1))n^2}$. For odd $n \equiv 3 \pmod 4$, a Hamiltonian decomposition of $K_n$ does not have an automorphism of order $4$.
\end{theorem}

\begin{proof}
The last statement was shown above. By Lemma~\ref{lem:count}, at most $n! \, n^{n^2/8 + O(n)}$ isomorphism classes have an automorphism of order $4$. At most $(n!)^2 n^{n^2/16 + O(n)}$ of these classes have an automorphism group of order at least $8$. It therefore suffices to find $g$ of order $4$ with $|\Fix(g)| \geq n^{(1/8+o(1))n^2}$. For $n = 4m+1$, Lemma~\ref{lem:liftz4} gives $|\Fix(g)| \geq H(2m+1)/2^m = n^{(1/8+o(1))n^2}$. For $n = 4m+2$, apply Lemma~\ref{lem:subdivide} to these decompositions. Since $g$ commutes with $s$, it permutes the edges $\{x, s(x)\}$. Hence, extending $g$ by $g(w) = w$ gives an element of $\Gamma$, and the resulting decompositions are invariant under it. For $n = 4m$ with $m$ odd, Lemma~\ref{lem:constructz4} and Theorem~1.3 of Glebov et al.~\cite{GLS} give $|\Fix(g)| \geq n^{(1/8+o(1))n^2}$, as in the proof of Theorem~\ref{thm:asym}. Let $n = 4m$ with $m$ even. The graph $J$ of Lemma~\ref{lem:constructz4even} has $4m$ vertices and degree at least $m/2 - 2$, and the graph $W^+$ has $2m + 1$ vertices and degree $m$. The same theorem gives $H(J) \geq m^{(1+o(1))m^2}$ and $H(W^+) \geq m^{(1+o(1))m^2}$. Since $m^{m^2} = n^{(1/16+o(1))n^2}$, this proves~\eqref{eq:twoparts}.
\end{proof}

\subsection{Automorphism Groups of Order Greater Than Two}

The number $T(G_n)$ is governed by the integer $b(n)$ of~\eqref{eq:lawT}.

\begin{theorem}\label{thm:T}
As $n \to \infty$ through odd values, $\log T(K_n) = (1/(2b(n)) + o(1)) \, n^2 \log n$. As $n \to \infty$ through even values,
\[
T(K_n - I) = \begin{cases} n^{(1/6+o(1))n^2} & \text{if } n \equiv 0, 2 \pmod 6, \\ n^{(1/8+o(1))n^2} & \text{if } n \equiv 4 \pmod 6. \end{cases}
\]
\end{theorem}

\begin{proof}
A group of order greater than $2$ contains a subgroup of odd prime order or of order $4$. Let $n$ be odd. By Theorem~\ref{thm:upper}, a subgroup of odd prime order $p$ of an automorphism group has $p \mid n(n-1)$. A subgroup of order $4$ is cyclic, since $\AGL(1,p)$ has cyclic Sylow $2$-subgroups and every other automorphism group has at most one involution. By Theorem~\ref{thm:z4}, such a subgroup exists only if $n \equiv 1 \pmod 4$. Hence, Lemma~\ref{lem:count} gives $T(K_n) \leq n^{n^2/(2b(n)) + O(n)}$. The decomposition of Walecki~\cite{Lucas}, on $\{\infty\} \cup \Z_{n-1}$, is invariant under $x \mapsto x + 1$, so $T(K_n) \geq 1$. For every fixed value $b$, Theorems~\ref{thm:asym} and~\ref{thm:z4} give $T(K_n) \geq Z_b(K_n) = n^{(1/(2b)+o(1))n^2}$ as $n \to \infty$ with $b(n) = b$. If $b(n) \to \infty$ along a sequence, then $0 \leq \log T(K_n)/(n^2 \log n) \leq 1/(2b(n)) + O(1/n) \to 0$. These two cases give the statement for odd $n$. For even $n \equiv 0, 2 \pmod 6$, the bounds $Z_3(K_n - I) \leq T(K_n - I) \leq n^{n^2/6 + O(n)}$ and Theorem~\ref{thm:asym} give the statement. For $n \equiv 4 \pmod 6$, an automorphism does not have order $3$. Hence, a group of order greater than $2$ contains a subgroup of order $4$ or of prime order at least $5$, and Lemma~\ref{lem:count} gives $T(K_n - I) \leq n^{n^2/8 + O(n)}$. Theorem~\ref{thm:z4} gives the lower bound.
\end{proof}

Together with \eqref{eq:Nasym}, the results of this section give the two laws stated in the introduction.

\begin{theorem}\label{thm:law}
Let $q$ be a prime or $q = 4$. Then
\[
\frac{\log Z_q(G_n)}{\log N(G_n)} = \frac{1}{q} + o(1)
\]
as $n \to \infty$ through the $q$-admissible orders if $q$ is a prime, and through the odd orders $n \equiv 1 \pmod 4$ and the even orders if $q = 4$. Moreover,
\[
\frac{\log T(G_n)}{\log N(G_n)} = \frac{1}{b(n)} + o(1)
\]
as $n \to \infty$.
\end{theorem}

\begin{proof}
By \eqref{eq:Nasym}, we have $\log N(G_n) = (1/2 + o(1)) \, n^2 \log n$. Theorems~\ref{thm:asym} and~\ref{thm:z4} give $\log Z_q(G_n) = (1/(2q) + o(1)) \, n^2 \log n$, and Theorem~\ref{thm:T} gives $\log T(G_n) = (1/(2b(n)) + o(1)) \, n^2 \log n$.
\end{proof}

\section{Hamiltonian Decompositions of $K_{11}$, $K_{13}$, and $K_{15}$}

Let $F_d = |\Fix(g_d)|$, where $g_d$ is an element of order $d$ with the cycle type in Table~\ref{tab:F}, and let $x_A$ be the number of isomorphism classes with automorphism group $A$. By Corollary~\ref{cor:prime} for $n = 11, 13$ and by Lemma~\ref{lem:groups15} below for $n = 15$, every element of order $d$ in an automorphism group other than $\AGL(1,n)$ is conjugate to $g_d$. Lemma~\ref{lem:incidence} then gives linear equations relating the numbers $x_A$ to the numbers $F_d$. For $n = 13$, one further count is needed.

\begin{table}[ht]
\centering
\begin{tabular}{rrrrr}
\toprule
$n$ & $d$ & Cycle type of $g_d$ & $|C_{\Sym(V)}(g_d)|$ & $F_d$ \\
\midrule
$11$ & $2$ & $2^5 1^1$ & $3840$ & $5{,}971{,}968$ \\
$11$ & $5$ & $5^2 1^1$ & $50$ & $1040$ \\
$11$ & $10$ & $10^1 1^1$ & $10$ & $48$ \\
$11$ & $11$ & $11^1$ & $11$ & $1$ \\
\midrule
$13$ & $2$ & $2^6 1^1$ & $46{,}080$ & $585{,}463{,}234{,}560$ \\
$13$ & $3$ & $3^4 1^1$ & $1944$ & $308{,}188{,}800$ \\
$13$ & $4$ & $4^3 1^1$ & $384$ & $1{,}150{,}976$ \\
$13$ & $6$ & $6^2 1^1$ & $72$ & $14{,}016$ \\
$13$ & $12$ & $12^1 1^1$ & $12$ & $176$ \\
$13$ & $13$ & $13^1$ & $13$ & $1$ \\
\midrule
$15$ & $2$ & $2^7 1^1$ & $645{,}120$ & $2{,}925{,}181{,}152{,}861{,}880{,}320$ \\
$15$ & $3$ & $3^5$ & $29{,}160$ & $6{,}642{,}633{,}303{,}360$ \\
$15$ & $5$ & $5^3$ & $750$ & $19{,}334{,}400$ \\
$15$ & $7$ & $7^2 1^1$ & $98$ & $425{,}040$ \\
$15$ & $14$ & $14^1 1^1$ & $14$ & $576$ \\
$15$ & $15$ & $15^1$ & $15$ & $0$ \\
\bottomrule
\end{tabular}
\caption{Numbers $F_d$ of Hamiltonian decompositions of $K_n$ invariant under an element $g_d$ of order $d$.}
\label{tab:F}
\end{table}

For $n = 11$, Lemma~\ref{lem:incidence} and Table~\ref{tab:F} give the $3140$ classes found by Colbourn~\cite{Colbourn}, with automorphism groups $\Z_2$ ($3108$ classes), $\Z_5$ ($20$), $\Z_{10}$ ($11$), and $\AGL(1,11)$ ($1$). With \eqref{eq:burnside} and $H(11) = 905{,}697{,}107{,}804{,}160$, confirmed independently by Mahajan~\cite{OEIS}, we recover the value $N(11) = 22{,}691{,}203$ of Mutoh~\cite{Mutoh}.

\begin{theorem}\label{thm:sym13}
The Hamiltonian decompositions of $K_{13}$ with a nontrivial automorphism group form $25{,}651{,}640$ isomorphism classes. Their automorphism groups are given in Table~\ref{tab:groups13}.
\end{theorem}

\begin{table}[ht]
\centering
\begin{tabular}{lr}
\toprule
$\Aut(\D)$ & Number of classes \\
\midrule
$\Z_2$ & $25{,}407{,}554$ \\
$\Z_3$ & $237{,}508$ \\
$\Z_4$ & $5964$ \\
$\Z_6$ & $554$ \\
$\Z_3 \rtimes \Z_4$ & $16$ \\
$\Z_{12}$ & $43$ \\
$\AGL(1,13)$ & $1$ \\
\midrule
Total & $25{,}651{,}640$ \\
\bottomrule
\end{tabular}
\caption{Automorphism groups of the Hamiltonian decompositions of $K_{13}$ with a nontrivial automorphism group.}
\label{tab:groups13}
\end{table}

\begin{proof}
Write $x_d = x_{\Z_d}$ and $y = x_{\Z_3 \rtimes \Z_4}$. By Corollary~\ref{cor:prime}, $x_{\AGL(1,13)} = 1$, and the other possible groups are those listed in Section~3. The group $\Z_3 \rtimes \Z_4$ has one element of order $2$, two of order $3$, six of order $4$, and two of order $6$. The group $\AGL(1,13)$ has $13$ elements of order $2$, and $26$ elements of each of the orders $3$, $4$, and $6$, and $52$ of order $12$. Lemma~\ref{lem:incidence} for $d = 12$, $6$, $4$, $3$, and $2$ gives
\begin{align*}
\frac{176}{12} &= \frac{x_{12} + 1}{3}, &
\frac{14{,}016}{72} &= \frac{x_6}{3} + \frac{y + x_{12} + 1}{6}, \\
\frac{1{,}150{,}976}{384} &= \frac{x_4 + y}{2} + \frac{x_{12} + 1}{6}, &
\frac{308{,}188{,}800}{1944} &= \frac{2x_3 + x_6}{3} + \frac{y + x_{12} + 1}{6},
\end{align*}
and
\[
\frac{585{,}463{,}234{,}560}{46{,}080} = \frac{x_2}{2} + \frac{x_4}{4} + \frac{x_6}{6} + \frac{y + x_{12} + 1}{12}.
\]
To determine $y$, count the pairs $a, b$ with $a$ of order $3$, $b$ of order $4$, and $bab^{-1} = a^{-1}$, together with a Hamiltonian decomposition invariant under both. Let $a = g_3$. An element $b$ of cycle type $4^3 1^1$ with $bab^{-1} = a^{-1}$ fixes the vertex fixed by $a$ and permutes the four orbits of $\langle a \rangle$ of length $3$. It induces a $4$-cycle on them. Otherwise, the involution $b^2$ maps one of these orbits of length $3$ to itself and fixes a vertex in it. This is impossible, since the only vertex fixed by $b^2$ is the vertex fixed by $a$. There are $3! = 6$ such $4$-cycles. Since $b a b^{-1} = a^{-1}$, the restriction of $b$ to an orbit of $\langle a \rangle$ is determined by the image of one vertex. This gives three choices for each of the first three orbits in the $4$-cycle, and the relation $b^4 = 1$ determines the last. Hence, there are $6 \cdot 3^3 = 162$ such elements $b$. The centralizer of $a$, of order $1944$, acts transitively on them by conjugation, so $|\Fix(\{a, b\})|$ is the same for all of them. It equals $192$. Among the possible automorphism groups, only $\Z_3 \rtimes \Z_4$ contains such pairs, $12$ of them. Indeed, in $\AGL(1,13)$ and in $\Z_{12}$, an element $b$ normalizing $\langle a \rangle$ fixes the vertex fixed by $a$ and therefore commutes with $a$. As in the proof of Lemma~\ref{lem:incidence}, we have $12y/12 = 162 \cdot 192/1944$, so $y = 16$. The equations then give $x_{12} = 43$, $x_6 = 554$, $x_4 = 5964$, $x_3 = 237{,}508$, and $x_2 = 25{,}407{,}554$.
\end{proof}

Burnside's lemma \eqref{eq:burnside}, with the terms $F_d/|C_{\Sym(V)}(g_d)|$ of Table~\ref{tab:F}, gives
\begin{equation}\label{eq:N13}
N(13) = \frac{H(13)}{13!} + \frac{501{,}817{,}111}{39}.
\end{equation}

It remains to compute $H(13)$. For a graph $Y$ and $j \geq 1$, let $h_j(Y)$ be the number of partitions of $E(Y)$ into $j$ Hamilton cycles of $Y$. Let $\overline{Y}$ be the complement of $Y$ in $K_n$.

\begin{lemma}\label{lem:split}
Let $n$ be odd, and let $1 \leq a < k$. Then
\[
\binom{k}{a} H(n) = \sum_{Y} \frac{n!}{|\Aut(Y)|} \, h_a(Y) \, h_{k-a}(\overline{Y}),
\]
where $Y$ runs over representatives of the isomorphism classes of $2a$-regular graphs on $n$ vertices.
\end{lemma}

\begin{proof}
Both sides count the pairs $\D, \mathcal{A}$ with $\D$ a Hamiltonian decomposition of $K_n$ and $\mathcal{A}$ a subset of $\D$ of size $a$. Indeed, the union $Y$ of the cycles of $\mathcal{A}$ is a $2a$-regular graph. The set $\mathcal{A}$ is one of the $h_a(Y)$ decompositions of $Y$, and $\D \setminus \mathcal{A}$ is one of the $h_{k-a}(\overline{Y})$ decompositions of $\overline{Y}$. A $2a$-regular graph $Y$ has $n!/|\Aut(Y)|$ labeled copies on $V$.
\end{proof}

\begin{theorem}\label{thm:N13}
We have
\[
H(13) = 30{,}605{,}395{,}022{,}482{,}266{,}272{,}563{,}200.
\]
Consequently, $K_{13}$ has $N(13) = 4{,}914{,}933{,}815{,}959{,}953$ nonisomorphic Hamiltonian decompositions, of which $4{,}914{,}933{,}790{,}308{,}313$ have a trivial automorphism group.
\end{theorem}

\begin{proof}
Apply Lemma~\ref{lem:split} with $n = 13$ and $a = 3$. Then $Y$ and $\overline{Y}$ are both $6$-regular. The program geng~\cite{nauty} generates the $367{,}860$ isomorphism classes of $6$-regular graphs on $13$ vertices. The sum in Lemma~\ref{lem:split} equals $20 \, H(13)$ with the value of $H(13)$ stated. Then \eqref{eq:N13} gives $N(13)$. Subtracting the $25{,}651{,}640$ classes of Theorem~\ref{thm:sym13} gives the number of classes with a trivial automorphism group.
\end{proof}

The right-hand side of \eqref{eq:N13}, which adds the fraction $501{,}817{,}111/39$ to $H(13)/13!$, is an integer, which the computation does not enforce.

\begin{lemma}\label{lem:groups15}
Let $\D$ be a Hamiltonian decomposition of $K_{15}$ with a nontrivial automorphism group. Then $\Aut(\D)$ is $\Z_2$, $\Z_3$, $\Z_5$, $\Z_7$, or $\Z_{14}$, and every element of $\Aut(\D)$ of order $d > 1$ has the cycle type of $g_d$ in Table~\ref{tab:F}.
\end{lemma}

\begin{proof}
Let $A = \Aut(\D)$. By Buratti and Del Fra~\cite{BDF}, an element of $A$ does not have cycle type $15^1$, so $F_{15} = 0$.

If $|A|$ is even, then by Theorem~\ref{thm:structure}, $A$ has one involution, fixes one vertex, and acts semiregularly on the other $14$ vertices. Hence, $|A|$ divides $14$, and $A$ is $\Z_2$ or $\Z_{14}$, since the dihedral group of order $14$ has seven involutions. Its elements of orders $2$, $7$, and $14$ have cycle types $2^7 1^1$, $7^2 1^1$, and $14^1 1^1$.

Let $|A|$ be odd. By Theorem~\ref{thm:structure}, $|A|$ divides $15 \cdot 14$, so $|A|$ divides $105$. A subgroup $B$ of $A$ has orbits of size $|B|$ and at most one orbit of size $\gcd(|B|, 15)$. Hence, an element of prime order $p$ has $p \in \{3, 5, 7\}$ and cycle type $3^5$, $5^3$, or $7^2 1^1$. A group of squarefree order is solvable, so by Hall's theorem, a group of composite squarefree order contains a subgroup of order $pq$ for primes $p \neq q$. For a subgroup $B$ of order $21$ or $35$, the orbits described above cannot cover $15$ vertices. A subgroup of order $15$ is cyclic and acts regularly, so it contains an element of cycle type $15^1$. Hence, $|A|$ is $3$, $5$, or $7$.
\end{proof}

\begin{theorem}\label{thm:sym15}
The Hamiltonian decompositions of $K_{15}$ with a nontrivial automorphism group form $9{,}068{,}983{,}703{,}520$ isomorphism classes. Of these, $9{,}068{,}641{,}966{,}944$ have automorphism group $\Z_2$, $341{,}699{,}244$ have $\Z_3$, $32{,}224$ have $\Z_5$, $5012$ have $\Z_7$, and $96$ have $\Z_{14}$.
\end{theorem}

\begin{proof}
The group $\Z_{14}$ has one element of order $2$, six of order $7$, and six of order $14$. Lemma~\ref{lem:incidence} and Table~\ref{tab:F} give
\begin{align*}
\frac{576}{14} &= \frac{6x_{\Z_{14}}}{14}, &
\frac{425{,}040}{98} &= \frac{6x_{\Z_7}}{7} + \frac{6x_{\Z_{14}}}{14}, &
\frac{19{,}334{,}400}{750} &= \frac{4x_{\Z_5}}{5},
\end{align*}
\[
\frac{6{,}642{,}633{,}303{,}360}{29{,}160} = \frac{2x_{\Z_3}}{3}, \qquad
\frac{2{,}925{,}181{,}152{,}861{,}880{,}320}{645{,}120} = \frac{x_{\Z_2}}{2} + \frac{x_{\Z_{14}}}{14}.
\]
Hence, $x_{\Z_{14}} = 96$, $x_{\Z_7} = 5012$, $x_{\Z_5} = 32{,}224$, $x_{\Z_3} = 341{,}699{,}244$, and $x_{\Z_2} = 9{,}068{,}641{,}966{,}944$.
\end{proof}

Burnside's lemma \eqref{eq:burnside} with the values of Table~\ref{tab:F} gives
\begin{equation}\label{eq:N15}
N(15) = \frac{H(15)}{15!} + \frac{158{,}709{,}208{,}459{,}632}{35}.
\end{equation}
Since $N(15)$ is an integer, $H(15) \equiv 859{,}328{,}870{,}400 \pmod{15!}$.

\section{Hamiltonian Decompositions of Cocktail Party Graphs}

In this section, $n \geq 4$ is even, $G = K_n - I$, and $k = (n-2)/2$. Here $\Gamma$ is the stabilizer of $I$ in $\Sym(V)$, of order $2^{n/2} (n/2)!$, and $N(K_n - I)$ is given by \eqref{eq:burnside}. The following lemma restricts the nonzero terms.

\begin{lemma}\label{lem:prime-even}
Let $\D$ be a Hamiltonian decomposition of $K_n - I$. Then $|\Aut(\D)|$ divides $n(n-2)$. Let $g \in \Aut(\D)$ have prime order $p$. Then one of the following holds.
\begin{enumerate}
\item We have $p = 2$, and $g$ has cycle type $2^{n/2}$ or $2^{k} 1^2$.
\item The prime $p$ divides $n$, and $g$ has cycle type $p^{n/p}$.
\item The prime $p$ divides $k$, and $g$ fixes at most two vertices.
\end{enumerate}
Let $g$ be an involution that fixes a vertex. Then $g$ fixes two vertices, and these are joined by an edge of $I$. Moreover, $\{x, g(x)\} \in I$ for every vertex $x$ not fixed by $g$.
\end{lemma}

\begin{proof}
Let a nonidentity element of $\Aut(\D)$ map an edge $e$ of $K_n - I$ to itself, and let $C$ be the member of $\D$ containing $e$. This element maps $C$ to itself, and it acts on $C$ as a nontrivial automorphism mapping $e$ to itself. Hence, it is the reflection of $C$ through the midpoints of $e$ and of the opposite edge, an involution without fixed vertices. In particular, only the identity fixes both ends of an edge of $K_n - I$. Hence, $\Aut(\D)$ acts semiregularly on the $n(n-2)$ ordered pairs of adjacent vertices, and $|\Aut(\D)|$ divides $n(n-2)$.

If $g$ fixes some $C \in \D$, then $g$ acts on $C$ as an automorphism of order $p$. As $n$ is even, it is a reflection through two vertices, a reflection through the midpoints of two edges, or a rotation of order $p$ dividing $n$. These give (i) and (ii). If $g$ does not fix a member of $\D$, then $p$ divides $|\D| = k$, and $g$ does not fix an edge of $K_n - I$. Two vertices fixed by $g$ span an edge fixed by $g$, so they are joined by an edge of $I$. Hence, $g$ fixes at most two vertices. This gives (iii). Let $g$ be an involution fixing a vertex. Then $g$ does not fix an edge of $K_n - I$. Hence, $\{x, g(x)\} \in I$ for every vertex $x$ not fixed by $g$. The vertices fixed by $g$ are pairwise joined by edges of $I$, so there are at most two of them. Since $n$ is even, there are two.
\end{proof}

For $n = 12$, we have $k = 5$. For an element of prime order, Lemma~\ref{lem:prime-even} allows the cycle types $2^6$, $2^5 1^2$, $3^4$, and $5^2 1^2$. It allows only one conjugacy class of $\Gamma$ of involutions with a fixed vertex. Hence, $\Fix(g) = \emptyset$ unless every power of $g$ of prime order is of one of these kinds. Table~\ref{tab:gamma} lists the $14$ nonidentity conjugacy classes of $\Gamma$ that satisfy this condition. Each element of $\Gamma$ permutes the six edges of $I$, and the cycle type of this permutation separates the classes with the same cycle type on $V$.

\begin{table}[ht]
\centering
\begin{tabular}{llrr}
\toprule
Cycle type of $g$ on $V$ & Cycle type of $g$ on $I$ & $|g^{\Gamma}|$ & $|\Fix(g)|$ \\
\midrule
$2^5 1^2$ & $1^6$ & $6$ & $536{,}229{,}888$ \\
$2^6$ & $1^6$ & $1$ & $308{,}011{,}008$ \\
$2^6$ & $2^1 1^4$ & $30$ & $98{,}746{,}368$ \\
$2^6$ & $2^2 1^2$ & $180$ & $134{,}646{,}784$ \\
$2^6$ & $2^3$ & $120$ & $322{,}564{,}096$ \\
$3^4$ & $3^2$ & $640$ & $67{,}968$ \\
$4^3$ & $2^3$ & $120$ & $13{,}312$ \\
$4^3$ & $4^1 2^1$ & $1440$ & $3968$ \\
$5^2 1^2$ & $5^1 1^1$ & $2304$ & $5088$ \\
$6^2$ & $3^2$ & $640$ & $168$ \\
$6^2$ & $6^1$ & $3840$ & $244$ \\
$10^1 1^2$ & $5^1 1^1$ & $2304$ & $48$ \\
$10^1 2^1$ & $5^1 1^1$ & $2304$ & $48$ \\
$12^1$ & $6^1$ & $3840$ & $4$ \\
\bottomrule
\end{tabular}
\caption{Nonidentity conjugacy classes of $\Gamma$ for $n = 12$ for which every power of prime order satisfies the conditions of Lemma~\ref{lem:prime-even}.}
\label{tab:gamma}
\end{table}

The number of decompositions invariant under the identity in \eqref{eq:burnside} is $H(K_{12} - I)$. A recursion over the Hamilton cycles through a fixed edge, memoized on canonical forms of the remaining graphs, gives
\begin{equation}\label{eq:H12}
H(K_{12} - I) = 26{,}099{,}888{,}828{,}940{,}288.
\end{equation}

\begin{theorem}\label{thm:even}
The numbers of Hamiltonian decompositions of $K_n - I$ and of their isomorphism classes, for even $n \leq 12$, are given in Table~\ref{tab:even}. In particular, $K_{12} - I$ has $566{,}405{,}345{,}587$ nonisomorphic Hamiltonian decompositions.
\end{theorem}

\begin{table}[ht]
\centering
\begin{tabular}{rrr}
\toprule
$n$ & $H(K_n - I)$ & $N(K_n - I)$ \\
\midrule
$4$ & $1$ & $1$ \\
$6$ & $6$ & $1$ \\
$8$ & $2816$ & $16$ \\
$10$ & $310{,}481{,}280$ & $81{,}314$ \\
$12$ & $26{,}099{,}888{,}828{,}940{,}288$ & $566{,}405{,}345{,}587$ \\
\bottomrule
\end{tabular}
\caption{The number $H(K_n - I)$ of Hamiltonian decompositions of $K_n - I$ and the number $N(K_n - I)$ of their isomorphism classes.}
\label{tab:even}
\end{table}

\begin{proof}
For $n = 12$, Table~\ref{tab:gamma} gives $\sum_{g \neq 1} |\Fix(g)| = 69{,}495{,}708{,}672$, and \eqref{eq:H12} gives $H(K_{12} - I)$. With $|\Gamma| = 46{,}080$, equation \eqref{eq:burnside} gives
\[
N(K_{12} - I) = \frac{26{,}099{,}888{,}828{,}940{,}288 + 69{,}495{,}708{,}672}{46{,}080} = 566{,}405{,}345{,}587.
\]
The same computation for $n \leq 10$ gives the other rows of Table~\ref{tab:even}.
\end{proof}

Every class with a nontrivial automorphism group meets $\Fix(g)$ for a representative $g$ of a conjugacy class of elements of prime order. For $n \leq 10$, these sets $\Fix(g)$ have at most $121{,}376$ members in total. Partitioning them into isomorphism classes with nauty~\cite{nauty} gives $S(K_n - I) = 1$, $1$, $13$, and $898$ for $n = 4$, $6$, $8$, and $10$. For $n = 12$, these sets have about $1.4 \times 10^9$ members in total, and we count their isomorphism classes as for $K_{13}$, with Lemma~\ref{lem:incidence}.

\begin{theorem}\label{thm:sym12}
The Hamiltonian decompositions of $K_{12} - I$ with a nontrivial automorphism group form $3{,}014{,}347$ isomorphism classes. Their automorphism groups are given in Table~\ref{tab:groups12}.
\end{theorem}

\begin{table}[ht]
\centering
\begin{tabular}{lr}
\toprule
$\Aut(\D)$ & Number of classes \\
\midrule
$\Z_2$ & $3{,}010{,}090$ \\
$\Z_3$ & $1357$ \\
$\Z_5$ & $312$ \\
$\Z_2^2$ & $2136$ \\
$\Z_4$ & $316$ \\
$\Z_6$ & $59$ \\
$S_3$ & $53$ \\
$\Z_{10}$ & $12$ \\
$D_6$ & $7$ \\
$\Z_2 \times \Z_6$ & $3$ \\
$\Z_3 \rtimes \Z_4$ & $1$ \\
$\Z_{12}$ & $1$ \\
\midrule
Total & $3{,}014{,}347$ \\
\bottomrule
\end{tabular}
\caption{Automorphism groups of the Hamiltonian decompositions of $K_{12} - I$ with a nontrivial automorphism group. Here $D_6$ is the dihedral group of order $12$.}
\label{tab:groups12}
\end{table}

\begin{proof}
By Lemma~\ref{lem:prime-even}, the order of an automorphism group divides $120$, so it is not divisible by $9$ or by $25$. If this order is divisible by $4$, then a Sylow $2$-subgroup contains a subgroup of order $4$. Otherwise, the order divides $30$, and the group is solvable. By Hall's theorem, such a group of composite order contains a subgroup of order $pq$ for primes $p \neq q$. A group of order $15$ is cyclic, and Table~\ref{tab:gamma} shows that an automorphism does not have order $15$. Hence, an automorphism group of composite order contains a subgroup isomorphic to $\Z_4$, $\Z_2^2$, $\Z_6$, $S_3$, $\Z_{10}$, or $D_5$. Up to conjugacy in $\Gamma$, we computed the decompositions invariant under each such subgroup that is allowed by Table~\ref{tab:gamma}. For $\Z_4$, $\Z_6$, and $\Z_{10}$, these are the sets $\Fix(g)$ of Table~\ref{tab:gamma}. For $\Z_2^2$ and $S_3$, the nonempty sets have at most $26{,}112$ members, and for $D_5$ they are empty. Partitioning the union of these sets into isomorphism classes with nauty gives the $2588$ classes whose automorphism group has composite order. Table~\ref{tab:groups12} lists these groups.

Every other class with a nontrivial automorphism group has automorphism group $\Z_p$ for $p \in \{2, 3, 5\}$. For each of the seven conjugacy classes $g^{\Gamma}$ of elements of prime order in Table~\ref{tab:gamma}, Lemma~\ref{lem:incidence} gives
\[
\frac{|\Fix(g)|}{|C_\Gamma(g)|} = \frac{p-1}{p} \, z_g + \sum_{\D} \frac{|\Aut(\D) \cap g^{\Gamma}|}{|\Aut(\D)|},
\]
where $\D$ runs over the $2588$ classes with an automorphism group of composite order. Here, $z_g$ is the number of classes for which $\Aut(\D)$ is cyclic of order $p$ and generated by an element of $g^{\Gamma}$. For the five classes of involutions, this gives $z_g = 139{,}642$, $13{,}264$, $128{,}384$, $1{,}050{,}676$, and $1{,}678{,}124$, in the order of Table~\ref{tab:gamma}. For the classes of order $3$ and $5$, it gives $z_g = 1357$ and $312$.
\end{proof}

\section{Computations}

This section describes the computation of $F_d$ in Table~\ref{tab:F}, $H(11)$, $H(13)$, $|\Fix(g)|$ for $g \in \Gamma$, and $H(K_{12} - I)$. All counts were accumulated in unsigned $128$-bit integers. The counting programs are written in C and compiled with gcc. The isomorphism classes and automorphism groups are computed with nauty~2.8.8~\cite{nauty}, called from C and from Python. The computations ran on two cores of an Intel Xeon processor at $2.3$ GHz with less than $3$ GB of memory.

For $g \in \Gamma$, a decomposition in $\Fix(g)$ is a union of orbits of $\langle g \rangle$ on Hamilton cycles whose members are pairwise edge-disjoint. The program lists all Hamilton cycles of $G$ as bit masks of edges, forms these orbits, and counts the partitions of $E(G)$ into unions of orbits. It branches on the uncovered edge contained in the fewest orbits and memoizes the count on the set of covered edges. This computed $F_5$, $F_{10}$ for $n = 11$, and all values in Table~\ref{tab:gamma}. For $F_4$, $F_6$, and $F_{12}$ with $n = 13$, we chose $g_d$ with $g_d^{d/2} = \sigma$, where $\sigma(x) = -x$ on $\Z_{13}$. By Lemma~\ref{lem:involution}, the cycles are then among the $23{,}040$ Hamilton cycles invariant under $\sigma$, each containing one of the six edges $\{x, -x\}$.

For the involution counts, \eqref{eq:U} gives $F_2 = 2^{\binom{k}{2}} U(k)$. The terminal vertices of the paths $P_x$ define a derangement $\pi$ of $X$. The program sums over the cycle types of $\pi$, weighted by the sizes of their conjugacy classes. For fixed $\pi$, it meets in the middle. It tabulates the multiplicities of the pairs covered by $P_x$ for the first $\lfloor k/2 \rfloor$ vertices $x$. Then, for each choice of the remaining paths, it looks up the complement. This gives $U(5) = 5832$, $U(6) = 17{,}866{,}920$, and $U(7) = 1{,}394{,}835{,}068{,}160$, hence the values of $F_2$ for $n = 11$, $13$, and $15$, in $4$ seconds.

For $n = 13$ and $d = 3$, let $g_3(x) = 3x$ on $\Z_{13}$. A member of $\Fix(g_3)$ is the union of two orbits $\{C, g_3C, g_3^2C\}$ of pairwise edge-disjoint Hamilton cycles. The program enumerates the $239{,}500{,}800$ Hamilton cycles of $K_{13}$, keeps the $7{,}721{,}568$ such orbits, and pairs each orbit containing the edge $\{0, 1\}$ with the orbits covering its complement. It took $8$ minutes. The same pass counts $\Fix(\{g_3, b\})$ for the elements $b$ normalizing $\langle g_3 \rangle$.

For $n = 15$ and $d \in \{7, 14\}$, let $\D \in \Fix(g_d)$. The dihedral group of order $30$ does not have an element of order $7$. Hence, a cycle of $\D$ is not invariant under the element $g_d^{d/7}$ of order $7$. If $d = 14$, then by Lemma~\ref{lem:involution}, every cycle of $\D$ is invariant under $g_{14}^7$. Hence, the orbits of $\langle g_d \rangle$ on $\D$ have length $7$, $\D = \{C, g_dC, \ldots, g_d^6C\}$, and $C$ meets each orbit $O$ of $\langle g_d \rangle$ on edges in $|O|/7$ edges. For $d = 14$, the cycle $C$ is invariant under the involution $g_{14}^7$, so it is one of the $322{,}560$ Hamilton cycles invariant under this involution. Of these cycles, $4032$ have $7$ pairwise edge-disjoint translates, which gives $F_{14} = 4032/7$. For $d = 7$, a search over the Hamilton cycles meeting each of the $15$ orbits of $\langle g_7 \rangle$ on edges in one edge finds $2{,}975{,}280$ such cycles, so $F_7 = 2{,}975{,}280/7$.

For $n = 15$ and $d \in \{3, 5\}$, let $g_d$ map $bd + r$ to $bd + (r + 1 \bmod d)$. The element $g_d$ acts on a cycle invariant under $g_d$ as a rotation. Hence, two vertices of one orbit of $\langle g_d \rangle$ are at distance at least $3$ on such a cycle, and an edge joining them does not lie on it. A member of $\Fix(g_d)$ thus consists of $f$ invariant cycles and of orbits $\{C, g_dC, \ldots, g_d^{d-1}C\}$, where $C$ meets each of the $105/d$ orbits on edges at most once. Here, $f = 2$ for $d = 5$, and $f \in \{1, 4\}$ for $d = 3$. There are $100$ invariant cycles for $d = 5$ and $1944$ for $d = 3$. For $d = 5$, and for $d = 3$ with $f = 4$, the program enumerates the cycles $C$ through the edge $\{0, 1\}$ that meet every orbit of edges inside an orbit of vertices. For each $C$, it records the set of orbits on edges that $C$ meets, and it counts the partitions of the remaining orbits into invariant cycles. For $d = 3$, this gives $152{,}230{,}674{,}240$ decompositions with $f = 4$. For $f = 1$, the normalizer of $\langle g_3 \rangle$, of order $58{,}320$, acts transitively on the $1944$ invariant cycles. For one invariant cycle $D$, the program enumerates directed Hamilton cycles starting at the vertex $0$. It keeps those that avoid the orbits in $D$ and meet every other orbit on edges at most once. There are $458{,}381{,}256$ such cycles. It pairs the resulting $822{,}759$ sets of orbits with their complements in the orbits not in $D$, which gives $3{,}338{,}684{,}480$ decompositions. Hence, $F_3 = 152{,}230{,}674{,}240 + 1944 \cdot 3{,}338{,}684{,}480$. These computations took less than $10$ minutes on one core.

Every Hamilton cycle of $K_n$ lies in the same number of Hamiltonian decompositions. Counting the pairs of a cycle and a decomposition containing it shows that this number is $H(n)/(n-2)!$. For $H(11)$, the program fixes a Hamilton cycle $C_0$ and counts the decompositions containing it by an exact cover search on $K_{11} - C_0$. After $C_0$ and two further cycles are chosen, the remaining edges form a $4$-regular graph $R$. The program counts the Hamilton cycles $C'$ of $R$ through its lowest edge such that $R - C'$ is a Hamilton cycle. This took $11$ minutes on two cores. For $K_{12} - I$, let $h(R)$ be the number of decompositions of a graph $R$ into edge-disjoint Hamilton cycles. Thus, $h(R) = 1$ if $R$ is a Hamilton cycle, and $h(R) = 0$ if $R$ is a disconnected $2$-regular graph. For the lowest edge $e$ of $R$, we have $h(R) = \sum_C h(R - C)$, where $C$ runs over the Hamilton cycles of $R$ containing $e$. Since $h(R)$ depends only on the isomorphism class of $R$, the program memoizes $h$ on the canonical form of $R$ given by nauty~\cite{nauty}. The graph $K_{12} - I$ has $6{,}385{,}920$ Hamilton cycles. After one cycle $C$ is removed, the complement of $R$ in $K_{12}$ is the cubic graph $I \cup C$, and the recursion stored $7927$ canonical forms in total. It took $8$ minutes on one core.

To compute $H(13)$, the program computes $h_3(Y)$ for each of the $367{,}860$ graphs $Y$ produced by geng. It enumerates the Hamilton cycles $C$ of $Y$ through its lowest edge and adds the values $h_2(Y - C)$. The graph $Y - C$ is $4$-regular, and $h_2(Y - C)$ is memoized on its canonical form. The memoization table reached $10{,}784$ of the $10{,}786$ isomorphism classes of $4$-regular graphs on $13$ vertices. The program also records $|\Aut(Y)|$ and the canonical form of $\overline{Y}$, and the sum of Lemma~\ref{lem:split} is formed by matching $\overline{Y}$ with its class. The computation took $4$ hours on two cores.

The programs are available at
\begin{center}
\url{https://github.com/ymchee66/hamiltonian-decompositions}
\end{center}
as release v1.0.

\section{Conclusion}

Symmetry and enumeration of Hamiltonian decompositions are related by a simple law. A cyclic automorphism group of prime order or of order $4$ asymptotically divides the logarithm of the number of isomorphism classes by the order of the group, as stated in~\eqref{eq:law}. Consequently, the Hamiltonian decompositions with a nontrivial automorphism group are rare, and almost all of them have automorphism group $\Z_2$. The classes with a larger automorphism group obey the law~\eqref{eq:lawT}, in which the arithmetic of $n$ determines the divisor $b(n)$.

Their rarity makes the decompositions with a nontrivial automorphism group a tool for exact enumeration. The structure of the automorphism groups reduces their classification to a count of fixed points, and Burnside's lemma then reduces the number of isomorphism classes to the number of labeled decompositions. In this way, we found the $25{,}651{,}640$ isomorphism classes with a nontrivial automorphism group for $K_{13}$ and the $9{,}068{,}983{,}703{,}520$ such classes for $K_{15}$. We also determined $N(13) = 4{,}914{,}933{,}815{,}959{,}953$ and $N(K_{12} - I) = 566{,}405{,}345{,}587$. For $K_{15}$, the number $N(15)$ now depends only on $H(15)$, which Lemma~\ref{lem:split} reduces to a sum over the $1{,}470{,}293{,}676$ isomorphism classes of $6$-regular graphs on $15$ vertices. Table~\ref{tab:summary} collects the values.

\begin{table}[ht]
\centering
\small
\begin{tabular}{rlrrr}
\toprule
$n$ & $G$ & $H(G)$ & $N(G)$ & $S(G)$ \\
\midrule
$4$ & $K_4 - I$ & $1$ & $1$ & $1$ \\
$5$ & $K_5$ & $6$ & $1$ & $1$ \\
$6$ & $K_6 - I$ & $6$ & $1$ & $1$ \\
$7$ & $K_7$ & $960$ & $2$ & $2$ \\
$8$ & $K_8 - I$ & $2816$ & $16$ & $13$ \\
$9$ & $K_9$ & $40{,}037{,}760$ & $122$ & $19$ \\
$10$ & $K_{10} - I$ & $310{,}481{,}280$ & $81{,}314$ & $898$ \\
$11$ & $K_{11}$ & $905{,}697{,}107{,}804{,}160$ & $22{,}691{,}203$ & $3140$ \\
$12$ & $K_{12} - I$ & $26{,}099{,}888{,}828{,}940{,}288$ & $566{,}405{,}345{,}587$ & $3{,}014{,}347$ \\
$13$ & $K_{13}$ & $30{,}605{,}395{,}022{,}482{,}266{,}272{,}563{,}200$ & $4{,}914{,}933{,}815{,}959{,}953$ & $25{,}651{,}640$ \\
$15$ & $K_{15}$ & & & $9{,}068{,}983{,}703{,}520$ \\
\bottomrule
\end{tabular}
\caption{Hamiltonian decompositions of $G = K_n$ for odd $n$ and of $G = K_n - I$ for even $n$. The values of $N(K_n)$ are due to Colbourn~\cite{Colbourn} for $n \leq 9$ and to Mutoh~\cite{Mutoh} for $n = 11$.}
\label{tab:summary}
\end{table}

For a fixed finite group $A$, let $Z_A(G_n)$ be the number of isomorphism classes of Hamiltonian decompositions of $G_n$ with automorphism group $A$. Lemma~\ref{lem:count} shows that $\log Z_A(G_n) / \log N(G_n) \leq 1/|A| + o(1)$. Theorems~\ref{thm:asym} and~\ref{thm:z4} show that this bound is attained for $A = \Z_p$ and $A = \Z_4$ at every order at which such an automorphism group can exist. It is natural to ask for which groups $A$ and orders $n$ the bound is attained. The smallest groups for which this question is open are $\Z_2^2$ and the two groups of order $6$.

\section*{Acknowledgments}

Research supported by SUTD Grant SKI 2021\_07\_04.

\section*{Declaration of Generative AI and AI-Assisted Technologies in the Manuscript Preparation Process}

During the preparation of this work, the authors used the large language models Claude Opus~5.5 and Claude Fable~5.2 (Anthropic). The models were used for literature searches, for writing and running the programs, and for assistance in drafting and editing the text. The programs compute the fixed-point counts, the numbers of labeled Hamiltonian decompositions, and the numbers of isomorphism classes reported in this paper. They are written in C and Python and use nauty~\cite{nauty}. The authors checked every proof and computation and take full responsibility for the content of the paper.

\end{document}